\documentclass[12pt,reqno]{amsart}
\usepackage{amsmath,amssymb,amsthm,mathtools}
\usepackage{amscd}
\usepackage[margin=1.1in]{geometry}
\usepackage{hyperref}
\usepackage[all,cmtip]{xy}
\usepackage{xcolor}
\usepackage[T1]{fontenc}
\usepackage[utf8]{inputenc}
\newtheorem{theorem}{Theorem}[section]
\newtheorem{proposition}[theorem]{Proposition}
\newtheorem{lemma}[theorem]{Lemma}

\theoremstyle{definition}

\newtheorem{example}[theorem]{Example}
\newtheorem{remark}[theorem]{Remark}
\newtheorem{question}[theorem]{Question}

\DeclareMathOperator{\Aut}{Aut}

\begin{document}
\title[RB operators and the YBE on nilpotent groups]{Rota--Baxter operators and the Yang--Baxter equation on nilpotent groups}
\author{Valeriy G. Bardakov}
\author{Birama Sangare}

\date{\today}

\address{Sobolev Institute of Mathematics, 4 Acad. Koptyug avenue, 630090, Novosibirsk, Russia.}
\address{Novosibirsk State Agrarian University, Dobrolyubova street, 160, Novosibirsk, 630039, Russia.}
\email{bardakov@math.nsc.ru}

\address{Novosibirsk State University, 2 Pirogova Street, 630090, Novosibirsk, Russia.}
\email{b.sangare@g.nsu.ru}

.

\maketitle

\begin{abstract}
We study Rota--Baxter operators on nilpotent groups and the skew braces they induce. We show that if the additive group of such a Rota--Baxter skew brace is nilpotent of class \(c\), then its multiplicative group is also nilpotent of class at most \(c\). Further, we address the following question: given a group \(G\) generated by a set \(A \subseteq G\) and a map \(f \colon A \to G\), under which conditions can \(f\) be extended to a Rota--Baxter operator \(G \to G\)? We give necessary and sufficient conditions for such a map to extend to a Rota--Baxter operator on the free nilpotent groups \(N_{2,2}\) and \(N_{3,2}\) of class \(2\) and ranks \(2\) and \(3\), respectively. We also construct an explicit family of \(\lambda\)-homomorphic skew braces on \(N_{n,2}\) and give associated non-degenerate set-theoretic solutions to the Yang--Baxter equation. Finally, we characterize when two Rota--Baxter operators on the same group give isomorphic skew braces.
\end{abstract}

\tableofcontents

\section{Introduction}

Rota--Baxter groups were introduced by Guo, Lang, and Sheng \cite{Guo2020}
as the group analogue of Rota--Baxter  algebras.
 Rota--Baxter algebra (an algebra with a Rota--Baxter operator) has a long history,
going back to Baxter \cite{Baxter} and Tricomi \cite{Tricomi}, and connects
to mathematical physics, number theory, operad theory, Hopf algebras and
combinatorics; see \cite{GuoMonograph, BES} for a monograph treatment.

Recall that a \emph{Rota--Baxter group} is a group $G$ equipped with a Rota--Baxter operator, that is a  map
$B\colon G\to G$ satisfying
\[
  B(g)B(h) = B\bigl(g\,B(g)\,h\,B(g)^{-1}\bigr)
\]
for all $g,h\in G$.  
 Rota--Baxter groups have been
studied in \cite{BG,Goncharov2020,JSZ}. Given a Rota--Baxter group
$(G,\cdot,B)$, the operation
\[
  x\circ_B y := x\,B(x)\,y\,B(x)^{-1}
\]
turns $G$ into a skew brace $(G,\cdot,\circ_B)$. Conversely, every skew brace embeds into a Rota--Baxter group
\cite{MR4370524}.

The present paper addresses four  questions posed in \cite{BG} and in ~\cite{MR4370524}:
\begin{enumerate}
  \item Which Rota--Baxter operators can be defined on a nilpotent group?
  \item Which skew braces arise on a nilpotent group from such operators?
  \item\label{Q:lifting} (Lifting problem) Let $G = \langle A \rangle$ be a group generated by a set $A = \{ a_i \mid i \in I \}$, and
let $U = \{u_i\}_{i \in I}$ be a subset of $G$ with the same cardinality as $A$.
Under which conditions can the map $f \colon A \to U$, $a_i \mapsto u_i$, $i \in I$,
be (uniquely) extended to an RB-operator $B \colon G \to G$?
  \item\label{Q:iso} (Isomorphism problem) Let $B$ and $B'$ be two Rota--Baxter operators on a group $G$. Under what conditions are the induced RB-skew braces $G(B)$ and $G(B')$ are isomorphic ?

\end{enumerate}

Several partial results on these  questions have already been obtained in the literature.
 For non-abelian nilpotent groups, Bardakov and Gubarev~\cite{BG} constructed families of Rota--Baxter operators from exact factorizations and showed that on any  nilpotent group $G$ of class $2$, the map $B_g(x) = g^{-1}x^{-1}g$ is a Rota--Baxter operator for every $g \in G$.
  More recently, Savelyev~\cite{Savelyev2026} classified all Rota--Baxter operators on finite extraspecial $p$-groups of order $p^3$. Relative Rota--Baxter operators and post-groups on nilpotent groups of class $2$  were studied in~\cite{BKSZZ2024}.

   The correspondence between Rota--Baxter groups, skew braces, and set-theoretic solutions to the Yang--Baxter equation was established in~\cite{MR4370524}, where it was shown that every skew brace embeds into a Rota--Baxter group and that every skew brace whose additive group is complete arises from a Rota--Baxter operator. Various notions of nilpotency for general skew braces were investigated in~\cite{SV,CSV2019}; however, for an arbitrary skew brace, nilpotency of the additive group does not in general imply nilpotency of the multiplicative group (see \cite{Nasybullov2019}). On the constructive side, $\lambda$-homomorphic skew braces were introduced by Bardakov, Neshchadim, and Yadav~\cite{VMM}. $\lambda$-homomorphic skew braces  on $\mathbb{Z}^2$ are studying  in~\cite{NN2025}.

This paper is organized as follows. Section~\ref{Sec_pre} recalls the necessary preliminaries on Rota--Baxter operators, on skew braces, on $\lambda$-homomorphic skew braces, Rota--Baxter skew braces, and the Yang--Baxter equation. 

 Section~\ref{RBNil} is dedicated to the second question. We consider Rota--Baxter nilpotent (solvable) group and prove that if this 
group of  is nilpotent of class~$c$
(Theorem~\ref{Nil}) or solvable of derived length~$c$ (Theorem~\ref{Sol}),
then the  multiplicative group of the corresponding Rota--Baxter skew brace is also nilpotent (resp.\ solvable) of class (resp.\ derived length) at most \(c\).

This section ends by showing that, under a suitable condition, any Rota--Baxter operator of weight $1$ on the free nilpotent Lie ring $L_{2,2}$ of class $2$ and rank $2$ lifts to a Rota--Baxter operator on the free nilpotent group $N_{2,2}$ (Proposition \ref{prop:central_Lie_L22}).

 In Section~\ref{RB sKew brace}, we construct some RB-skew braces on the free  nilpotent group $N_{n,2}$ of  class $2$ and rank \(n\) (Propositions~\ref{Proposition 4.2} and ~\ref{prop:skew_braces_4.3}). This gives a particular answer on the first question.
 
 Section~\ref{extensions} is dedicated to the lifting problem (see Question~\ref{Q:lifting}). We give  necessary and sufficient conditions for a map on a generating set to extend to Rota--Baxter operators
on the free nilpotent groups $N_{2,2}$ and $N_{3,2}$
(Theorems~\ref{Theorem 3.11} and ~\ref{Theorem 3.18}) of class $2$ and ranks $2$ and $3$, respectively. 

 In Section~\ref{Yang--Baxter equation} we construct an explicit family of \(\lambda\)-homomorphic skew left braces on \(N_{n,2}\) (Theorem \ref{thm:lambda-hom-skew-brace}) and give
non-degenerate set-theoretic solutions of the Yang--Baxter equation
(Theorems~\ref{thm:S-YBE} and ~\ref{Thm:YBE_N2_Exemple_Exact}). 

Section~\ref{Iso} addresses Question~\ref{Q:iso}. We give some conditions under which  two Rota--Baxter operators on the
same group give isomorphic skew braces (Proposition~\ref{Proposition 4.1}).

In Section~\ref{questions}, we  formulate  several questions for future research.
\bigskip
  

\section{Preliminaries}\label{Sec_pre}

In this section we recall well known results on Rota--Baxter operators, on skew braces, on Rota--Baxter skew braces and on the Yang--Baxter equation (see monographs \cite{GuoMonograph, BES}). 

\subsection{Rota--Baxter operators on algebras and on groups}

Let $\Bbbk$ be a field (or, more generally, a commutative unital ring) and let $A$ be a $\Bbbk$-algebra (not necessarily associative). A $\Bbbk$-linear map $R \colon A \to A$ is called a \emph{Rota--Baxter operator of weight $\lambda \in \Bbbk$} if
\[
  R(x)R(y) = R\bigl(R(x)y + xR(y) + \lambda xy\bigr)
\]
for all $x, y \in A$. In particular, when $L$ is a Lie ring (viewed as a $\mathbb{Z}$-algebra with multiplication given by the Lie bracket $[\cdot, \cdot]$), a $\mathbb{Z}$-linear map $B_{\mathrm{Lie}} \colon L \to L$ is a \emph{Rota--Baxter operator of weight $1$} on $L$ if
\[
  [B_{\mathrm{Lie}}(u), B_{\mathrm{Lie}}(v)] = B_{\mathrm{Lie}}\bigl([B_{\mathrm{Lie}}(u), v] + [u, B_{\mathrm{Lie}}(v)] + [u, v]\bigr)
\]
for all $u, v \in L$.  

Rota--Baxter operators on groups were introduced in \cite{Guo2020}, where a connection was found  between Rota--Baxter operators on Lie groups and on the corresponding Lie algebras.
 Let~$G$ be a group, then  a
 map $B\colon G\to G$ is called a {\it Rota--Baxter operator} (or {\it RB-operator}) if
\begin{equation}\label{RB}
B(g)B(h) = B( g B(g) h B(g)^{-1} )
\end{equation}
for all $g,h\in G$.

A group $G$ is called {\it factorizable} if $G = HL$ for some of its subgroups $H$ and $L$.
The expression $G = HL$ is called a {\it factorization} of $G$.
If additionally $H\cap L = \{e\}$, then such a factorization is called exact.

\begin{example}[\cite{Guo2020}]\label{RBexamples}
Let $G$ be a group. Then
\begin{enumerate}
\item [a)] the map $B_{0}(g) = e$ is an RB-operator on $G$;
\item [b)] the map $B_{-1}(g) = g^{-1}$ is an RB-operator on $G$;
\item [c)] given an exact factorization $G = HL$,
a map $B\colon G\to G$ defined by $B(hl) = l^{-1}$ for $h\in H$, $l\in L$, is a Rota--Baxter operator on~$G$.
\end{enumerate}
\end{example}

An RB-operator arising from an exact factorization as in Example~\ref{RBexamples}(c) is called \emph{splitting}.

Given an RB-group $(G,B)$, we may define a new binary operation $\circ \colon G \times G \to G$~\cite{Guo2020}, which has the following properties.

\begin{proposition}[\cite{Guo2020}]\label{prop:Derived}
Let $(G,B)$ be a Rota--Baxter group.
\begin{enumerate}
\item The pair $(G,\circ_B)$, with the multiplication
\begin{equation}\label{R-product}
g\circ_B h = gB(g)hB(g)^{-1},
\end{equation}
where $g,h\in G$, is also a group.
\item The operator $B$ is a Rota--Baxter operator on the group $(G, \circ)$.
\item The map $B\colon (G, \circ_B)\to (G, \cdot)$
is a homomorphism of Rota--Baxter groups.
\end{enumerate}
\end{proposition}

Some connection between Rota--Baxter operators on $G$ and endomorphisms on $G$ gives

\begin{proposition}[\cite{BG}] \label{prop:RB-Hom}
\begin{enumerate}
\item Let $(G, B)$ be a Rota--Baxter group and $B$ an automorphism of $G$. Then $G$ is abelian.
\item If $G$ is a group and $H$ is its abelian subgroup,
then any homomorphism (or antihomomorphism) $B\colon G \to H$ is a Rota--Baxter operator.
\end{enumerate}
\end{proposition}

\subsection{Skew  braces, $\lambda$-homomorphic skew braces, and  Rota--Baxter skew braces} \label{RBsb}

The brace-type identity has earlier roots in the work of Andrunakievi{\v{c}}
\cite{Andrunakievic1948} and in Kurosh's textbook \cite{Kurosh1968}; the term
\emph{skew left brace} and its modern axiomatization in terms of two group
laws on the same set were introduced by Guarnieri and Vendramin \cite{GV2017}
for studying non-involutive set-theoretic solutions to the Yang--Baxter
equation.
We recall the needed facts from \cite{GV2017,SV}. A \emph{skew left brace}
is a set $A$ with two group structures $(A,\cdot)$ and $(A,\circ)$ such that
\begin{equation}\label{LSbrace}
  a \circ (b \cdot c) = (a \circ b)\cdot a^{-1}\cdot (a \circ c)
\end{equation}
for all $a,b,c\in A$, where $a^{-1}$ denotes the inverse of~$a$ in $A^{(\cdot)}$. We call $A^{(\cdot)}$ and $A^{(\circ)}$ the {\it additive} and {\it multiplicative} groups of the skew left brace, respectively.
For simplicity, we often denote a~skew left brace $(A,\cdot,\circ)$ by~$A$. A skew left brace~$A$ is said to be a~\emph{left brace} if $A^{(\cdot)}$ is an abelian group.

Similarly, $(A,\cdot,\circ)$ is called a~{\it skew right brace}
if $A^{(\cdot)} = (A,\cdot)$ and $A^{(\circ)} = (A,\circ)$ are groups satisfying
\begin{equation}\label{RightBrace}
(b \cdot c) \circ a  =  (b \circ a) \cdot a^{-1} \cdot (c\circ a)
\end{equation}
for all $a,b,c\in A$.
If $(A,\cdot,\circ)$ is both a skew left brace and a skew right brace,
then we say that $A$ is a \emph{two-sided skew brace}. Further, we use \emph{skew brace} as shorthand for \emph{skew left
brace}.

A skew brace $(G,\cdot,\circ)$ is \emph{trivial} if the two operations
coincide, i.e.\ $a\cdot b = a\circ b$ for all $a,b\in G$.

Let $(G, \cdot, \circ)$ be a~skew brace.
As proved in~\cite{GV2017}, the map
\[
\lambda \colon (G, \circ) \to \Aut (G, \cdot),\quad a \mapsto \lambda_a,
\]
where $\lambda_a(b) = a^{-1} \cdot (a \circ b)$, is a~group homomorphism.
For each $a \in G$, the map $\lambda_a \colon G \to G$ is bijective with inverse
\begin{equation} \label{lambda-inverse}
\lambda_a^{-1} \colon G \to G,\quad b \mapsto a^{\circ(-1)} \circ (a \cdot b).
\end{equation}
It follows that
$a \circ b = a \cdot \lambda_a(b),\quad a \cdot b = a \circ \lambda_a^{-1}(b)$ and the inverse $a^{\circ(-1)}$ of $a \in G$ with respect to $\circ$ is given by
$\lambda_a^{-1} (a^{-1})$.

Conversely, given  a group homomorphism~$\lambda \colon (G, \circ) \to \Aut(G, \cdot)$, one can construct
a skew brace (see~\cite[Proposition~1.9]{GV2017}).

Note that, in general, $\lambda$ is a homomorphism from the multiplicative group $(G,\circ)$ to $\Aut(G,\cdot)$, not from the additive group $(G,\cdot)$. If the same map $\lambda$, regarded as a map on the additive group,
\[
\lambda \colon (G, \cdot) \to \Aut (G, \cdot),\quad a \mapsto \lambda_a,
\]
is also a~group homomorphism (which is an additional condition), then $(G, \cdot, \circ)$ is said to be a \emph{$\lambda$-homomorphic skew brace} (see~\cite{VMM}).

The next statement gives a connection between RB-groups and skew braces.

\begin{proposition} [\cite{BG}]\label{RBToSLB}
Let $(G,\cdot)$ be a group and $B \colon G \to G$ be a Rota--Baxter operator. Put
$a \circ_B b = aB(a)bB(a)^{-1}$. Then $(G, \cdot, \circ_B)$ is a skew brace.
\end{proposition}
If $G(B) = (G, \cdot, \circ_B)$ is a skew brace, defined by an RB-operator~$B$ on $(G,\cdot)$, then it is called   a {\it Rota--Baxter skew brace} or, more briefly,  an {\it RB-skew brace}.
Then, for each $a\in G$, the map $\lambda_a$ is defined by the rule
$\lambda_a(b) = B(a)bB(a)^{-1}$,
is an inner automorphism of~$G^{(\cdot)}$.

Using the operators $B_0$ and $B_{-1}$, we can construct the following skew braces:

\begin{example}
\begin{enumerate}
\item $G(B_0)$ is a trivial skew brace;
\item $G(B_{-1})$ is isomorphic to the trivial skew brace.
\end{enumerate}
\end{example}
Any endomorphism of an abelian group is an RB-operator, and any skew brace constructed from this RB-group is trivial.

Throughout the paper, we use the commutator convention $[x, y] = x^{-1}y^{-1}xy$ in $(G, \cdot)$ and $[x, y]_\circ = \bar{x} \circ \bar{y} \circ x \circ y$ in $(G, \circ)$, where $\bar{x}$ denotes the inverse of $x$ in $(G, \circ)$.

\subsection{Yang--Baxter equation}
A set-theoretic solution to the Yang--Baxter equation (YBE) on a set $X$
is a bijective map $S\colon X\times X \to X\times X$ such that
\begin{equation}\label{YBE}
(S \times \mathrm{id})(\mathrm{id} \times S)(S \times \mathrm{id}) = (\mathrm{id} \times S)(S \times \mathrm{id})(\mathrm{id} \times S).
\end{equation}
Writing $S(a, b) = (\sigma_a(b), \tau_b(a))$ for maps $\sigma_a, \tau_b \colon X \to X$ ($a, b \in X$), a solution $S$ of~\eqref{YBE} is called \emph{non-degenerate} if $\sigma_a$ and $\tau_b$ are bijective for all $a,b\in X$. A solution $S$ is called \emph{involutive} if $S^2 = \mathrm{id}$.

Throughout the paper, we use the conjugation convention $a^b := b^{-1}ab$ in a group $(G,\cdot)$.

\begin{theorem}[\cite{MR4370524}]\label{MR4370524}
Let $(G,\cdot,B)$ be a Rota--Baxter group. Put $\lambda_{g_1}(g_2) = B(g_1)g_2B(g_1)^{-1}$ for $g_1,g_2\in G$. Then the map $S\colon G\times G \to G\times G$ defined by
\[
S(g_1,g_2) = \Bigl(\lambda_{g_1}(g_2),\ \lambda_{\lambda_{g_{1}}(g_2)}^{-1}\bigl((g_{1}\circ g_2)^{-1}g_{1}(g_{1}\circ g_2)\bigr)\Bigr) = \Bigl(\lambda_{g_1}(g_2),\ g_1^{\lambda_{g_1}(g_2)B(\lambda_{g_1}(g_2))}\Bigr)
\]
is a non-degenerate set-theoretic solution to the Yang--Baxter equation. Moreover, $S$ is involutive if and only if $g_1g_2= g_2g_1$ for all $g_1, g_2\in G$.
\end{theorem}

\bigskip


\section{Rota--Baxter operators on nilpotent groups}\label{RBNil}

Let $(G, \cdot, B)$ be an RB-group. As we seen in Subsection \ref{RBsb}, we can define a Rota--Baxter skew brace $G(B) = (G, \cdot, \circ_B)$, where 
\[
g \circ_B h = g B(g) h B(g)^{-1}, \qquad g, h \in G.
\]
If the operator $B$ is understandable, we will write $\circ$ instead $\circ_B$.

\subsection{Nilpotency and solvability of RB-skew braces}
The main goal of this subsection is to prove that if in an RB-skew brace $G(B) = (G, \cdot, \circ)$ the additive group $(G, \cdot)$ is nilpotent (resp.\ solvable), then the multiplicative group $(G, \circ)$ is also nilpotent (resp.\ solvable).

Denote by $G_n$, $n = 1, 2, \ldots$, the lower central series of a group $G$, that is,
\[
G_1 = G, \qquad G_2 = G' = [G, G], \qquad G_{i+1} = [G_i, G], \qquad i = 2, 3, \ldots.
\]
If $G_{c+1} = \{e\}$, then $G$ is said to be a  nilpotent group of class at most $c$, if, in addition $G_{c} \not = \{e\}$,  then $G$ is said to be a  nilpotent group of class  $c$.

If $(G, \cdot, \circ)$ is a skew brace, then $\{G_n^{(\cdot)}\}$ and $\{G_n^{(\circ)}\}$ denote the lower central series in $(G, \cdot)$ and $(G, \circ)$, respectively.

\begin{lemma} \label{Iden}
Let $(G, \cdot, \circ_B)$ be an RB-skew brace. Then:
\begin{enumerate}

\item $B(G_n^{(\circ)}) \leq G_n^{(\cdot)}$ for all $n = 1, 2, \ldots$;
\item for all $g, h \in G$, we have $g \circ h \equiv g \cdot h \pmod{G_{2}^{(\cdot)}}$;
\item if $g \in G_n^{(\circ)} \cap G_n^{(\cdot)}$, then $\bar{g} \equiv g^{-1} \pmod{G_{n+1}^{(\cdot)}}$.
\end{enumerate}
\end{lemma}

\begin{proof}
1) This follows immediately from Proposition \ref{prop:Derived}.

2) We have $B(g) h B(g)^{-1} = h (h^{-1} B(g) h B(g)^{-1}) = h [h, B(g)^{-1}]$. Thus,
\[
g \circ h = g B(g) h B(g)^{-1} = g h [h, B(g)^{-1}].
\]
Since $[h, B(g)^{-1}] \in G_2^{(\cdot)}$, it follows that $g \circ h \equiv g \cdot h \pmod{G_2^{(\cdot)}}$.

3) Since $g \circ \bar{g} = g B(g) \bar{g} B(g)^{-1} = e$, solving for $\bar{g}$ yields
\[
\bar{g} = B(g)^{-1} g^{-1} B(g) = g^{-1} (g B(g)^{-1} g^{-1} B(g)) = g^{-1} [g^{-1}, B(g)].
\]
If $g \in G_n^{(\circ)} \cap G_n^{(\cdot)}$, then $g^{-1} \in G_n^{(\cdot)}$, and by part~1) we also have $B(g) \in G_n^{(\cdot)}$. Consequently, $[g^{-1}, B(g)] \in [G_n^{(\cdot)}, G_n^{(\cdot)}] \subseteq [G_n^{(\cdot)}, G] = G_{n+1}^{(\cdot)}$, which implies $\bar{g} \equiv g^{-1} \pmod{G_{n+1}^{(\cdot)}}$.
\end{proof}

\begin{theorem} \label{Nil}
If $(G, \cdot, \circ)$ is an RB-skew brace in which $(G, \cdot)$ is a  nilpotent group of class $c$, then the multiplicative group $(G, \circ)$ is nilpotent of class at most $c$.
\end{theorem}

\begin{proof}
We first prove by induction on $n \geq 1$ that
\begin{equation}\label{eq:lcs_inclusion}
G_n^{(\circ)} \subseteq G_n^{(\cdot)} \qquad \text{for all } n \geq 1.
\end{equation}
For $n = 1$, we have $G_1^{(\circ)} = G = G_1^{(\cdot)}$. Suppose that $G_k^{(\circ)} \subseteq G_k^{(\cdot)}$ holds for all $1 \leq k \leq n$ (for some $n \geq 1$). Let $g \in G_n^{(\circ)}$ and $h \in G_1^{(\circ)} = G$. By the induction hypothesis and Lemma~\ref{Iden}(1), both $g$ and $B(g)$ belong to $G_n^{(\cdot)}$. 

 Considering the multiplicative commutator $[g, h]_\circ = \bar{g} \circ (\bar{h} \circ g \circ h)$, using $x \circ y = x B(x) y B(x)^{-1}$ and $B(\bar{x}) = B(x)^{-1}$, we obtain in $(G, \cdot)$:
\begin{align*}
[g, h]_\circ &= \bar{g} B(\bar{g}) \bigl(\bar{h} B(\bar{h}) (g \circ h) B(h)\bigr) B(g) = \\
&= \bar{g} B(g)^{-1} \bar{h} B(h)^{-1} \bigl(g B(g) h B(g)^{-1}\bigr) B(h) B(g).
\end{align*}
Using the commutator identities
$$
B(g)^{-1} \bar{h} =\bar{h} B(g)^{-1}  [B(g)^{-1}, \bar{h}],~~~h B(g)^{-1} = B(g)^{-1} h [h, B(g)^{-1}],
$$ 
we have
\begin{align*}
[g, h]_\circ &=\bar{g} B(g)^{-1} \bar{h} B(h)^{-1} (g B(g) h B(g)^{-1}) B(h) B(g) = \\
&= \bar{g} \bar{h} B(g)^{-1} [B(g)^{-1}, \bar{h}]  B(h)^{-1} g h [h, B(g)^{-1}] B(h) B(g).
\end{align*}

By modulo  $G_{n+1}^{(\cdot)}$ the last expression is equal to 
$$
\bar{g} \bar{h} B(g)^{-1}  B(h)^{-1} (g h B(h) B(g)) = \bar{g} \bar{h} g h  [g h, B(h) B(g)] \equiv e \mod{G_{n+1}^{(\cdot)}}.
$$
Hence $[g, h]_\circ \in G_{n+1}^{(\cdot)}$ for all $g \in G_n^{(\circ)}$ and $h \in G$. Since $G_{n+1}^{(\circ)}$ is generated by such commutators $[g, h]_\circ$, we conclude that $G_{n+1}^{(\circ)} \subseteq G_{n+1}^{(\cdot)}$, which completes the induction.

In particular, if $(G, \cdot)$ is nilpotent of class $c$, then $G_{c+1}^{(\cdot)} = \{e\}$, which implies $G_{c+1}^{(\circ)} = \{e\}$. Thus $(G, \circ)$ is nilpotent of class at most $c$.
\end{proof}
\begin{remark}
The bound on the nilpotency class in Theorem~\ref{Nil} can be strict. For instance, the free nilpotent group $N_{2,2}$ of class $2$ admits a Rota--Baxter operator $B$ such that the multiplicative group $(N_{2,2},\circ)$ is abelian (see Theorem~\ref{Thm:YBE_N2_Exemple_Exact} below for an explicit construction). Thus the nilpotency class drops from $2$ to $1$.
\end{remark}

For a solvable group, we replace the lower central series by the derived series (or commutator series):
\[
G^{(0)} = G, \qquad G^{(1)} = G' = [G, G], \qquad G^{(i+1)} = [G^{(i)}, G^{(i)}], \qquad i = 1, 2, \ldots.
\]
A group $G$ is  solvable of derived length $c$ if $G^{(c)} = \{e\}$.

If $(G, \cdot, \circ)$ is a skew brace, we denote the derived series in the additive group by $\{G^{(\cdot)(i)}\}$ and in the multiplicative group by $\{G^{(\circ)(i)}\}$.

Since the terms of the derived series $G^{(i)}$ are also characteristic subgroups and $B \colon (G, \circ) \to (G, \cdot)$ is a group homomorphism (by Proposition \ref{prop:Derived}), we  have
\[
B(G^{(\circ)(i)}) \leq G^{(\cdot)(i)} \qquad \text{for all } i = 0, 1, 2, \ldots.
\]
Moreover, by the exact same computation as in Lemma~\ref{Iden}(3), if $g \in G^{(\circ)(k)} \cap G^{(\cdot)(k)}$, then $g^{-1}, B(g) \in G^{(\cdot)(k)}$, so $[g^{-1}, B(g)] \in [G^{(\cdot)(k)}, G^{(\cdot)(k)}] = G^{(\cdot)(k+1)}$, and hence
\begin{equation}\label{eq:derived_inv}
\bar{g} = g^{-1}[g^{-1}, B(g)] \equiv g^{-1} \pmod{G^{(\cdot)(k+1)}}.
\end{equation}

\begin{theorem} \label{Sol}
If $(G, \cdot, \circ)$ is an RB-skew brace in which $(G, \cdot)$ is  solvable group of derived length $c$, then the multiplicative group $(G, \circ)$ is solvable of derived length at most $c$.
\end{theorem}

\begin{proof}
We prove by induction on $k \geq 0$ that
\begin{equation*}
G^{(\circ)(k)} \subseteq G^{(\cdot)(k)}.
\end{equation*}
The case $k = 0$ is immediate since $G^{(\circ)(0)} = G = G^{(\cdot)(0)}$. Assume that $G^{(\circ)(k)} \subseteq G^{(\cdot)(k)}$ for some $k \geq 0$, and let $g, h \in G^{(\circ)(k)}$.

For  the commutator $[g, h]_\circ = \bar{g} \circ (\bar{h} \circ g \circ h)$, we have:
\begin{align*}
[g, h]_\circ &= \bar{g} B(g)^{-1} \bar{h} B(h)^{-1} \bigl(g B(g) h B(g)^{-1}\bigr) B(h) B(g) = \\
&= \bar{g} B(g)^{-1} B(h)^{-1} h^{-1} g B(g) h B(g)^{-1} B(h) B(g).
\end{align*}
By the induction hypothesis, $g, h\in G^{(\circ)(k)} \subseteq G^{(\cdot)(k)}$, and since $B(G^{(\circ)(k)}) \leq G^{(\cdot)(k)}$, we have $B(g), B(h), B(g)^{-1}, B(h)^{-1} \in G^{(\cdot)(k)}$. Since $G^{(\cdot)(k)} / G^{(\cdot)(k+1)}$ is abelian, any two elements of $G^{(\cdot)(k)}$ commute modulo $G^{(\cdot)(k+1)}$. Therefore, we have
\begin{align*}
[g, h]_\circ &\equiv \bar{g}  g h^{-1} hB(g)^{-1} B(g) B(g)^{-1} B(g) B(h)^{-1} B(h) \pmod{G^{(\cdot)(k+1)}} \\
&\equiv \bar{g}g \pmod{G^{(\cdot)(k+1)}}\equiv g^{-1}g =e\pmod{G^{(\cdot)(k+1)}}.
\end{align*}
Thus, an argument similar to that of the previous theorem concludes the proof.
\end{proof}
\begin{remark}
The bound on the derived length in Theorem~\ref{Sol} can also be strict. Indeed, in Theorem~\ref{Thm:YBE_N2_Exemple_Exact} below with the free nilpotent group $G = N_{2,2}$, the group $(G, \cdot)$ is solvable of derived length $c = 2$ (since $G^{(\cdot)(1)} = [G, G] = Z(G) \neq \{e\}$ and $G^{(\cdot)(2)} = \{e\}$), whereas $(G, \circ) \cong \mathbb{Z}^3$ is abelian, and hence solvable of derived length $1 < 2$.
\end{remark}

Recall that an automorphism $\varphi \in \mathrm{Aut}(G)$ is said to be  \emph{central} if $\varphi(x)x^{-1} \in Z(G)$ for all $x \in G$ (equivalently, $\varphi$ commutes with every inner automorphism of $G$). Next, we give a method for construction of RB-operators on a group $G$ from a given one using a central automorphism.

\begin{proposition}\label{Proposition 3.6}
Let $(G, \cdot, B)$ be a RB-group and let $\varphi$ be a central automorphism of $(G, \cdot)$. Then the map $\varphi B \colon G \to G$, defined by $(\varphi B)(g) = \varphi(B(g))$ for $g \in G$, is an RB-operator on $G$.
\end{proposition}

\begin{proof}
We must show that for all $g, h \in G$,
\[
(\varphi B)(g) \cdot (\varphi B)(h) = (\varphi B)\Bigl(g \cdot (\varphi B)(g) \cdot h \cdot \bigl((\varphi B)(g)\bigr)^{-1}\Bigr),
\]
that is,
\[
\varphi(B(g)) \cdot \varphi(B(h)) = \varphi\Bigl(B\bigl(g \cdot \varphi(B(g)) \cdot h \cdot (\varphi(B(g)))^{-1}\bigr)\Bigr).
\]
Since $\varphi$ is an automorphism of $(G, \cdot)$, we have $\varphi(B(g)) \cdot \varphi(B(h)) = \varphi(B(g) \cdot B(h))$. Applying $\varphi^{-1}$ to both sides, we obtain
\[
B(g) \cdot B(h) = B\bigl(g \cdot \varphi(B(g)) \cdot h \cdot (\varphi(B(g)))^{-1}\bigr).
\]
Since $\varphi$ is a central automorphism, we have $\varphi(B(g)) B(g)^{-1} = z$ for some $z \in Z(G)$, and hence $\varphi(B(g)) = B(g) z$. Thus
\[
g \cdot \varphi(B(g)) \cdot h \cdot (\varphi(B(g)))^{-1} = g \cdot B(g) z \cdot h \cdot z^{-1} B(g)^{-1} = g \cdot B(g) \cdot h \cdot B(g)^{-1}.
\]
Therefore, the required identity reduces to
\[
B(g) \cdot B(h) = B\bigl(g \cdot B(g) \cdot h \cdot B(g)^{-1}\bigr),
\]
which holds since $B$ is an RB-operator on $G$.
\end{proof}

\subsection{Graded Rota--Baxter operators on nilpotent groups and their associated Lie rings}

Let $G$ be a group with lower central series
$G = G_1 \supseteq G_2 \supseteq \cdots$, and let
$L(G) = \bigoplus_{k \ge 1} G_k/G_{k+1}$ be its associated graded Lie ring
(see~\cite[Chapter~IV]{Serre1992}). By~\cite[Proposition~9.1]{BG}, if $B$ is a
Rota--Baxter operator on $G$ such that $B(G_k) \subseteq G_k$ for all $k \ge 1$,
then $B$ induces a Rota--Baxter operator $B_{\mathrm{Lie}} \colon L(G) \to L(G)$
of weight $1$, defined by $B_{\mathrm{Lie}}(gG_{k+1}) = B(g)G_{k+1}$ for
$g \in G_k$. In particular, when $G = N_{n,c}$, the Lie ring
$L_{n,c} := L(N_{n,c})$ is the free nilpotent Lie ring of class $c$ and rank $n$.
The following proposition addresses the converse direction (from 
Lie RB-operators to group RB-operators) for $n = c = 2$.

\begin{proposition}\label{prop:central_Lie_L22}
Let $G = N_{2,2} = \langle a, b \rangle$ be the free nilpotent group of class~$2$ and rank $2$, and let $L_{2,2} = L_1 \oplus L_2$ be its associated graded Lie ring, where $L_1 = G_1/G_2$ and $L_2 = G_2/G_3 \cong G_2$. Let $B_{\mathrm{Lie}} \colon L_{2,2} \to L_{2,2}$ be a Rota--Baxter operator of weight $1$ on $L_{2,2}$ such that $B_{\mathrm{Lie}}(L_k) \subseteq L_{k+1}$ for $k = 1, 2$ (where $L_3 = \{0\}$). Then there exists a Rota--Baxter operator $B$ on $N_{2,2}$ such that
\[
B_{\mathrm{Lie}}(xG_{k+1}) = B(x)G_{k+2} \qquad \text{for all } x \in G_k \quad (k = 1, 2).
\]
\end{proposition}

\begin{proof}
Let $\bar{a} = aG_2$ and $\bar{b} = bG_2$ be the free generators of $L_1$. Since $G_3 = \{e\}$, the group $L_2 = G_2/G_3$ is identified with $G_2$ and is generated, as an abelian group, by the single element $[\bar{a}, \bar{b}] = [a, b]$; thus $L_2 \cong \mathbb{Z}$. Since $B_{\mathrm{Lie}}(L_1) \subseteq L_2$, there exist integers $\gamma, \gamma_1 \in \mathbb{Z}$ such that
\[
B_{\mathrm{Lie}}(\bar{a}) = \gamma [a, b], \qquad B_{\mathrm{Lie}}(\bar{b}) = \gamma_1 [a, b].
\]
Set $t = a^{-\gamma_1} b^{\gamma} \in N_{2,2}$. Using the bilinearity of the commutator in $N_{2,2}$, we obtain in $L_2$:
\[
[a, t] = [a, a^{-\gamma_1} b^{\gamma}] = [a, b]^\gamma = \gamma [a, b] = B_{\mathrm{Lie}}(\bar{a}),
\]
and similarly
\[
[b, t] = [b, a^{-\gamma_1} b^{\gamma}] = [b, a]^{-\gamma_1} = [a, b]^{\gamma_1} = \gamma_1 [a, b] = B_{\mathrm{Lie}}(\bar{b}).
\]
We now verify $B_{\mathrm{Lie}}(xG_{k+1}) = [x, t]G_{k+2}$ for $k = 1$ and $k = 2$:
\begin{itemize}
\item For \(k=1\), the equality to be checked is
\[
B_{\mathrm{Lie}}(xG_2)=[x,t]G_3 \qquad (x\in G_1).
\]
Write \(x=a^m b^n c^r\), with \(m,n,r\in\mathbb Z\) and \(c=[a,b]\in Z(N_{2,2})\). Since \(c\) is central, it disappears in \(G_1/G_2\), so
\[
xG_2=m\bar a+n\bar b\in L_1.
\]
By \(\mathbb Z\)-linearity of \(B_{\mathrm{Lie}}\), the left-hand side is
\[
B_{\mathrm{Lie}}(xG_2)=mB_{\mathrm{Lie}}(\bar a)+nB_{\mathrm{Lie}}(\bar b).
\]
Using \(B_{\mathrm{Lie}}(\bar a)=[a,t]\) and \(B_{\mathrm{Lie}}(\bar b)=[b,t]\), this becomes
\[
B_{\mathrm{Lie}}(xG_2)=m[a,t]+n[b,t].
\]
On the other hand, since \(c\) is central, \([x,t]=[a^m b^n c^r,t]=[a,t]^m[b,t]^n\). Hence, in additive notation in \(L_2\cong G_2\),
\[
[x,t]G_3=m[a,t]+n[b,t].
\]
The two expressions coincide, so
\[
B_{\mathrm{Lie}}(xG_2)=[x,t]G_3.
\]
\item For \(k=2\), since \(G_3=\{e\}\), we have \(L_2=G_2/G_3\cong G_2\) and \(L_3=\{0\}\). For \(x\in G_2=Z(N_{2,2})\), we have \([x,t]=e\), so \([x,t]G_4=0\in L_3\); on the other hand, \(xG_3\in L_2\) and \(B_{\mathrm{Lie}}(L_2)\subseteq L_3=\{0\}\), so \(B_{\mathrm{Lie}}(xG_3)=0\). Thus the equality holds.
\end{itemize}
Since $B(x)=[x,t]\in G_2=Z(N_{2,2})$ for all $x\in N_{2,2}$, the map $B$ takes values in the abelian subgroup $G_2$ of $N_{2,2}$. Moreover, $B$ is a group homomorphism: for all $x,y\in N_{2,2}$, the bilinearity of the commutator in the class-$2$ nilpotent group $N_{2,2}$ gives
\[
B(xy)=[xy,t]=[x,t][y,t]=B(x)B(y).
\]
Hence, by Proposition~\ref{prop:RB-Hom}(b), $B$ is a Rota--Baxter operator on $N_{2,2}$.
\end{proof}

\bigskip


\section{Lifting problem for   nilpotent groups of class $2$}\label{RB sKew brace}

 Let \(N_{n,2}\) be  a free  nilpotent group of  class $2$ and rank \(n\), that is  the quotient
\[
N_{n,2}=F_n/\gamma_3(F_n),
\]
where \(F_n\) is the free group of rank \(n\) with free generators
\(x_1,\ldots,x_n\), and \(\gamma_3(F_n)=[[F_n,F_n],F_n]\). This group can be defined by the generators and defining relations:
\[
N_{n,2}=\langle x_1,\ldots,x_n\mid [[x_i,x_j],x_k]=e,\
1\leq i,j,k\leq n\rangle.
\]

 For a fixed integer $s$ with $0 < s < n$, put
\[
H = \langle x_1, x_2, \ldots, x_s \rangle,~~
L = \langle [x_i, x_j] \mid 1 \leq i \leq s < j \leq n \rangle, ~~
M = \langle x_{s+1}, x_{s+2}, \ldots, x_n \rangle.
\]
By \cite[Proposition~4.4]{BG}, the map $B \colon N_{n,2} \to N_{n,2}$ defined by $B(h l m) = C(l) m^{-1}$ (for $h \in H$, $l \in L$, $m \in M$), where $C$ is an RB-operator on $L$, is an RB-operator on $N_{n,2}$. Since $L$ is abelian, we can take as $C$ any endomorphism of $L$.

\begin{example}\label{example 3.5}
Let
\[
N_{2,2} = \langle a, b \mid [c, a] = [c, b] = e~ \mbox{where}~c = [a, b] \rangle 
\]
be the  free nilpotent group of class $2$ and rank $2$. In this case,
\[
H = \langle a \rangle, \qquad L = \langle c \rangle, \qquad M = \langle b \rangle,
\]
and for any fixed $d \in \mathbb{Z}$, the map
\[
B(a^{\alpha} c^{\gamma} b^{\beta}) = c^{d \gamma} b^{-\beta}, \qquad \alpha, \beta, \gamma \in \mathbb{Z},
\]
is an RB-operator on $N_{2,2}$. In particular,
\[
B(a) = e, \qquad B(b) = b^{-1}, \qquad B(c) = c^d.
\]
\end{example}

We construct some RB-operators on a free  nilpotent group $G$ of class $2$ in the following proposition.

\begin{proposition}\label{Proposition 4.2}
Let $G = N_{n,2}$ be a free  nilpotent group of class $2$ with basis $x_1, x_2, \ldots, x_n$, $n > 1$. Put $H = \langle x_2, x_3, \ldots, x_n, G' \rangle$, where $G' = [G,G]$.
\begin{enumerate}
\item The map $B \colon G \to G$ defined by $B(x_1^{\alpha}a) = x_1^{\alpha\beta}$, where $\beta \in \mathbb{Z}$ is fixed, $a \in H$, and $\alpha \in \mathbb{Z}$, is an RB-operator on $G$.

\item For a fixed element $a \in G$, the map
\[
\varphi_a \colon G \to [G,G], \qquad \varphi_a(x) = [x, a]
\]
is a Rota--Baxter operator on $G$.

\item For any element
\[
g = x_1^{\alpha_1}x_2^{\alpha_2}\ldots x_n^{\alpha_n}\prod_{1\leq i<j\leq n} [x_i,x_j]^{\beta_{ij}}, \qquad \alpha_i, \beta_{ij} \in \mathbb{Z},
\]
of $G$ and any fixed $d \in \mathbb{Z}$, the map
\[
B(g) = x_n^{-\alpha_n}\ldots x_{s+1}^{-\alpha_{s+1}}\prod_{\substack{1\leq i\leq s < j\leq n}} [x_i,x_j]^{d\beta_{ij}}\prod_{s+1\leq p<q\leq n} [x_p,x_q]^{-\beta_{pq}}
\]
is an RB-operator on $G$.
\end{enumerate}
\end{proposition}

\begin{proof}
1) By \cite[Proposition~4.6]{BG}, it suffices to prove that $G = \langle x_1 \rangle \ltimes H$. First, $H$ is a normal subgroup of $G$: indeed, for all $i \geq 2$, we have $x_1^{-1}x_i x_1 = x_i[x_i,x_1] \in H$ since $[x_i,x_1] \in G'$.

Any element $g \in G$ can be written in the form
\[
g = x_1^{\alpha_1}x_2^{\alpha_2}\ldots x_n^{\alpha_n}\prod_{1\leq i<j\leq n} [x_i,x_j]^{\beta_{ij}} = x_1^{\alpha_1}a, \qquad \alpha_i, \beta_{ij} \in \mathbb{Z},
\]
where
\[
a = x_2^{\alpha_2}\ldots x_n^{\alpha_n}\prod_{1\leq i<j\leq n} [x_i,x_j]^{\beta_{ij}} \in H.
\]
In the abelianization $G/G' \cong \mathbb{Z}^n$, the image of $H$ is the subgroup generated by $\bar{x}_2, \dots, \bar{x}_n$. If $x_1^k \in H$, then $\bar{x}_1^{\,k} \in \langle \bar{x}_2, \dots, \bar{x}_n\rangle$ in the free abelian group $\mathbb{Z}^n$, so $k = 0$. Thus $\langle x_1 \rangle \cap H = \{e\}$, and hence $G = \langle x_1 \rangle \ltimes H$.

2) It suffices to show that $\varphi_a$ is a group homomorphism  (see  Proposition~\ref{prop:RB-Hom}b)). 

For all $x, y \in G$, the commutator identity
\[
[xy,a] = [x,a]^y [y,a]
\]
holds, where $[x,a]^y = y^{-1}[x,a]y$. Since $[x,a] \in [G,G] \subseteq Z(G)$, we have $y^{-1}[x,a]y = [x,a]$. Hence
\[
[xy,a] = [x,a][y,a],
\]
i.e., $\varphi_a(xy) = \varphi_a(x)\varphi_a(y)$. Therefore $\varphi_a$ is a group homomorphism.

3) Since $G$ is a nilpotent group of class $2$, all commutators $[x_i, x_j]$ are central in $G$. Thus, any element $g \in G$ decomposes as
\begin{align*}
g &= x_1^{\alpha_1}x_2^{\alpha_2}\ldots x_n^{\alpha_n}\prod_{1\leq i<j\leq n} [x_i,x_j]^{\beta_{ij}} \\
&= x_1^{\alpha_1}\ldots x_s^{\alpha_s}x_{s+1}^{\alpha_{s+1}}\ldots x_n^{\alpha_n}\prod_{\substack{1\leq i\leq s \\ s+1\leq j\leq n}} [x_i,x_j]^{\beta_{ij}}\prod_{1\leq u<v\leq s} [x_u,x_v]^{\beta_{uv}}\prod_{s+1\leq p<q\leq n} [x_p,x_q]^{\beta_{pq}} \\
&= \underbrace{x_1^{\alpha_1}\ldots x_s^{\alpha_s}\prod_{1\leq u<v\leq s} [x_u,x_v]^{\beta_{uv}}}_{\in H}\underbrace{\prod_{\substack{1\leq i\leq s < j\leq n}} [x_i,x_j]^{\beta_{ij}}}_{\in L}\underbrace{x_{s+1}^{\alpha_{s+1}}\ldots x_n^{\alpha_n}\prod_{s+1\leq p<q\leq n} [x_p,x_q]^{\beta_{pq}}}_{\in M}.
\end{align*}
 Since $x_n^{-\alpha_n}\ldots x_{s+1}^{-\alpha_{s+1}} = (x_{s+1}^{\alpha_{s+1}}\ldots x_n^{\alpha_n})^{-1}$,  we have
\[
m^{-1} = x_n^{-\alpha_n}\ldots x_{s+1}^{-\alpha_{s+1}}\prod_{s+1\leq p<q\leq n} [x_p,x_q]^{-\beta_{pq}},
\]
for any $$m = x_{s+1}^{\alpha_{s+1}}\ldots x_n^{\alpha_n}\prod_{s+1\leq p<q\leq n} [x_p,x_q]^{\beta_{pq}} \in M.$$
Applying \cite[Proposition~4.4]{BG} with the endomorphism $C(l) = l^d$ of $L$ gives $B(hlm) = C(l)m^{-1}$, which coincides with the stated formula for $B(g)$.
\end{proof}

In the following proposition, we describe the multiplicative groups $(G, \circ)$ of the RB-skew braces $(G, \cdot, \circ)$ arising from Proposition~\ref{Proposition 4.2}.

\begin{proposition}\label{prop:skew_braces_4.3}
Let $G = N_{n,2}$ ($n > 1$) and let $(G, \cdot, \circ)$ be the RB-skew brace induced by an operator $B$ from Proposition~\ref{Proposition 4.2}.
\begin{enumerate}
\item If $B(x_1^{\alpha}a) = x_1^{\alpha\beta}$ ($a \in H$, $\alpha \in \mathbb{Z}$), then $(G, \circ) = \langle x_1 \rangle \ltimes H$, where $(H, \circ) = (H, \cdot)$. In particular, if $\beta = -1$, then $(G, \circ) \cong \mathbb{Z} \times H$; if $\beta = 0$, then $(G, \circ) = (G, \cdot)$.

\item If $B = \varphi_a$ for some $a \in G$, then $(G, \circ) = (G, \cdot)$, so the resulting RB-skew brace is trivial.

\item If $B$ is the Rota--Baxter operator from ~3) of Proposition~\ref{Proposition 4.2} for a fixed $s \in \{1, \dots, n-1\}$ and $d \in \mathbb{Z}$, then the multiplicative group $(G, \circ)$ decomposes as the direct product
\[
(G, \circ) \cong N_{s,2} \times \mathbb{Z}^{s(n-s)} \times N_{n-s,2},
\]
where $N_{1,2} \cong \mathbb{Z}$.
\end{enumerate}
\end{proposition}

\begin{proof}
1) Since $x_1$ and $B(x_1) = x_1^{\beta}$ commute, we have $x_1^{\circ(\alpha)} = x_1^{\alpha}$ for all $\alpha \in \mathbb{Z}$. Moreover $B(H) = \{e\}$ implies $(H, \circ) = (H, \cdot)$. For any $a, b \in H$ and $\alpha, \gamma \in \mathbb{Z}$, we have
\[
(x_1^{\alpha}a) \circ(x_1^{\gamma}b) = x_1^{\alpha}a\, x_1^{\alpha\beta}(x_1^{\gamma}b)x_1^{-\alpha\beta} = x_1^{\alpha+\gamma}\bigl(x_1^{-(\alpha\beta+\gamma)}a\,x_1^{\alpha\beta+\gamma}\bigr)\bigl(x_1^{-\alpha\beta}b\,x_1^{\alpha\beta}\bigr).
\]
In particular, $x_1^{\circ(-1)} \circ a \circ x_1 = x_1^{-1}\bigl(x_1^{-\beta}a\,x_1^{\beta}\bigr)x_1 = x_1^{-(\beta+1)}a\,x_1^{\beta+1}=a[a,x_1^{\beta+1}] \in H$. Hence $(G, \circ) = \langle x_1 \rangle \ltimes H$ with the stated action.

2) Since $\varphi_a(G) \subseteq [G,G] \subseteq Z(G)$, for all $x, y \in G$ we obtain
\[
x \circ y = x\varphi_a(x)y\varphi_a(x)^{-1} = xy.
\]

3) As in the proof of Proposition~\ref{Proposition 4.2}(3), consider the subgroups
\[
H = \langle x_1, \dots, x_s \rangle \cong N_{s,2}, \qquad
L = \langle [x_i, x_j] \mid 1 \leq i \leq s < j \leq n \rangle \cong \mathbb{Z}^{s(n-s)},
\]

\[
M = \langle x_{s+1}, \dots, x_n \rangle \cong N_{n-s,2}
\]
of $(G, \cdot)$. Let $g_1 = h_1l_1m_1$ and $g_2 = h_2l_2m_2$ with $h_i \in H$, $l_i \in L \subseteq Z(G)$, and $m_i \in M$ ($i = 1, 2$). Since $B(g_1) = l_1^d m_1^{-1}$ and $l_1, l_2 \in Z(G)$, we obtain
\begin{align*}
g_{1}\circ g_{2} &= (h_{1}l_{1}m_{1})\cdot B(g_{1})\cdot (h_{2}l_{2}m_{2})\cdot B(g_{1})^{-1} \\
&= (h_{1}l_{1}m_{1})\cdot (l_{1}^{d}m_{1}^{-1})\cdot (h_{2}l_{2}m_{2})\cdot (m_{1}l_{1}^{-d}) \\
&= h_{1}m_{1}m_{1}^{-1}h_{2}l_{1}l_{2}m_{2}m_{1} \\
&= h_{1}h_{2}l_{1}l_{2}m_{2}m_{1}.
\end{align*}
This shows that $(G, \circ) = H \times L \times M^{\mathrm{op}}$, where $M^{\mathrm{op}} \cong M$ via the anti-automorphism $m \mapsto m^{-1}$. Consequently, $(G, \circ) \cong N_{s,2} \times \mathbb{Z}^{s(n-s)} \times N_{n-s,2}$.

\end{proof}

\bigskip


\section{Extensions of maps on generators to Rota--Baxter operators}\label{extensions}

The following question was formulated in \cite{BG}.

\begin{question}[{\cite[Question~7.1]{BG}}]\label{Question 3.9}
Let $G = \langle A \rangle$ be a group generated by a set $A = \{ a_i \mid i \in I \}$.
Suppose that $U = \{u_i\}_{i \in I}$ is a subset of $G$ with the same cardinality as $A$.
Under which conditions can the map $f \colon A \to U$, $a_i \mapsto u_i$, $i \in I$,
be (uniquely) extended to an RB-operator $B \colon G \to G$?
\end{question}
\subsection{Extensions of maps on generators to RB--operators of $N_{2,2}$}
We study this question \ref{Question 3.9} for a free nilpotent group of class  $2$. On $N_{2,2}$
define a map on the generators
\[
f \colon
\begin{cases}
a \mapsto a^{\alpha} b^{\beta} c^{\gamma}, \\
b \mapsto a^{\alpha_1} b^{\beta_1} c^{\gamma_1},
\end{cases}
\]
for $\alpha, \alpha_1, \beta, \beta_1, \gamma, \gamma_1 \in \mathbb{Z}$. Let us denote
\[
[f] = \begin{pmatrix} \alpha & \beta \\ \alpha_1 & \beta_1 \end{pmatrix}, \qquad
\delta_f = \det([f]) = \alpha \beta_1 - \beta \alpha_1, \qquad
t_f = 1 + \operatorname{tr}([f]) = 1 + \alpha + \beta_1.
\]

Suppose that $f$ extends to an RB-operator $B$ on the group $\langle a, b \rangle^{(\circ)}$  generated by $a$ and $b$. By induction on $k \in \mathbb{Z}$, one obtains the following formulas.

\begin{lemma} \label{Step}
In $\langle a, b \rangle^{(\circ)}$, for any integer $k \in \mathbb{Z}$, the following identities hold:
\begin{enumerate}
\item $a^{\circ(k)} = a^k c^{- \beta k(k-1)/2}$ and $B\bigl(a^{\circ(k)}\bigr) = a^{k \alpha} b^{k \beta} c^{k \gamma - \alpha \beta k(k-1)/2}$;

\item $b^{\circ(k)} = b^k c^{- \alpha_1 k(k-1)/2}$ and $B\bigl(b^{\circ(k)}\bigr) = a^{k \alpha_1} b^{k \beta_1} c^{k \gamma_1 - \alpha_1 \beta_1 k(k-1)/2}$;

\item $[a, b]_\circ^{\circ(k)} = (\bar{a} \circ \bar{b} \circ a \circ b)^{\circ(k)} = c^{k(1+\alpha+\beta_1)} = c^{k t_f}$
and $B\bigl([a, b]_\circ^{\circ(k)}\bigr) = c^{k(\alpha \beta_1 - \beta \alpha_1)} = c^{k \delta_f}$.
\end{enumerate}
\end{lemma}

\begin{proof}
Recall that $B \colon \langle a, b \rangle^{(\circ)} \to (N_{2,2}, \cdot)$ is a group homomorphism, so $B(x^{\circ(k)}) = B(x)^k$ for all $x \in \langle a, b \rangle^{(\circ)}$ and $k \in \mathbb{Z}$. Moreover, since $[a, b] = c \in Z(N_{2,2})$, we have $b^v a^u = a^u b^v c^{-uv}$ for all $u, v \in \mathbb{Z}$, which yields by a standard induction
\begin{equation}\label{eq:power_N22}
(a^u b^v c^w)^k = a^{ku} b^{kv} c^{kw - uv k(k-1)/2} \qquad \text{for all } u, v, w, k \in \mathbb{Z}.
\end{equation}

1) Applying \eqref{eq:power_N22} to $B(a) = a^\alpha b^\beta c^\gamma$  gives $B(a^{\circ(k)}) = B(a)^k = a^{k\alpha} b^{k\beta} c^{k\gamma - \alpha\beta k(k-1)/2}$. 

For the first identity, we proceed by induction on $k \geq 1$, the case $k = 1$ is trivial.

Suppose that the formula holds for $k \geq 1$ and use $b^{k\beta} a b^{-k\beta} = a c^{-k\beta}$. Thus, we obtain
\[
a^{\circ(k+1)} = a^{\circ(k)} \circ a = a^{\circ(k)} B(a)^k a B(a)^{-k} = a^k c^{-\beta k(k-1)/2} \bigl(a c^{-k\beta}\bigr) = a^{k+1} c^{-\beta k(k+1)/2}.
\]
For $k = 0$, we have $a^{\circ(0)} = e = a^0 c^0$. For $k = -m < 0$ ($m \geq 1$), since $B(a^{\circ(m)}) = B(a)^m$ and $B(a)^{-m} a^{-m} B(a)^m = a^{-m} c^{-m^2\beta}$, the inverse formula $\overline{x} = B(x)^{-1} x^{-1} B(x)$ yields
\begin{align*}
a^{\circ(-m)} = \overline{a^{\circ(m)}} &= B(a)^{-m} \bigl(a^m c^{-\beta m(m-1)/2}\bigr)^{-1} B(a)^m \\
&= a^{-m} c^{-m^2\beta + \beta m(m-1)/2} = a^{-m} c^{-\beta (-m)(-m-1)/2},
\end{align*}
so the identity holds for all $k \in \mathbb{Z}$.

2) The proof is analogous to that of 1), using \eqref{eq:power_N22} for $B(b) = a^{\alpha_1} b^{\beta_1} c^{\gamma_1}$ and the conjugation relation $a^{k\alpha_1} b a^{-k\alpha_1} = b c^{-k\alpha_1}$.

3) A direct computation of $[a, b]_\circ = \bar{a} \circ \bar{b} \circ a \circ b$  gives $[a, b]_\circ = c^{1 + \alpha + \beta_1} = c^{t_f}$. Also, we have
\[
B([a, b]_\circ) = [B(a), B(b)] = [a^\alpha b^\beta c^\gamma, a^{\alpha_1} b^{\beta_1} c^{\gamma_1}] = c^{\alpha\beta_1 - \beta\alpha_1} = c^{\delta_f}.
\]
Since the operation $\circ$ coincides with the usual multiplication on $Z(N_{2,2})$, we have 

$[a, b]_\circ^{\circ(k)} = (c^{t_f})^{\circ(k)} = c^{k t_f}$ and $B([a, b]_\circ^{\circ(k)}) = B([a, b]_\circ)^k = c^{k \delta_f}$ for all $k \in \mathbb{Z}$.
\end{proof}

\bigskip

Since $\langle a, b \rangle^{(\circ)}$ is a  nilpotent group of class at most $2$ (by Theorem~\ref{Nil}), any of its elements can be represented in the form
\[
a^{\circ(k)} \circ b^{\circ(l)} \circ [a, b]_\circ^{\circ(m)}
\]
for some integers $k, l, m$. To determine whether this subgroup coincides with $N_{2,2}$, we rewrite this element as a  word in $N_{2,2}$:
\[
a^{\circ(k)} \circ b^{\circ(l)} \circ [a, b]_\circ^{\circ(m)} = a^{k} b^{l} c^{m(1+\alpha + \beta_1) + kl \alpha - \alpha_1 l(l-1)/2 - \beta k(k-1)/2}.
\]

\begin{theorem}\label{Theorem 3.11}
\begin{enumerate}
\item If \(|t_f| = |1+\alpha + \beta_1| = 1\), then
\(\langle a, b \rangle^{(\circ)} = N_{2,2}\) and the map \(f\) can be uniquely
extended to an RB-operator on \(N_{2,2}\).

\item If \(|t_f| > 1\) and \(t_f\) does not divide \(\delta_f\), then
\(\langle a, b \rangle^{(\circ)} \neq N_{2,2}\) and the map \(f\) cannot be
extended to an RB-operator on \(N_{2,2}\).

\item If \(t_f = 0\) and \(\delta_f = 0\), then the group
\(\langle a, b \rangle^{(\circ)}\) is abelian and the map \(f\) can be extended
to an infinite family of RB-operators on \(N_{2,2}\) determined by
\(B(c) = c^{z_0}\), where \(z_0 \in \mathbb{Z}\) is arbitrary.

\end{enumerate}
\end{theorem}

\begin{proof}
1) The inclusion \(\langle a, b \rangle^{(\circ)} \subseteq N_{2,2}\) is
evident. Conversely, let \(g \in N_{2,2}\) be an arbitrary element, written in
normal form as \(g = a^x b^y c^z\) for some integers \(x, y, z\). This element
lies in \(\langle a, b \rangle^{(\circ)}\) if there exist integers \(k, l, m\)
such that
\[
a^x b^y c^z = a^{k} b^{l} c^{m(1+\alpha + \beta_1) + kl \alpha
- \alpha_1 l(l-1)/2 - \beta k(k-1)/2}.
\]
Taking \(k = x\), \(l = y\), and
\[
m = \frac{1}{1+\alpha + \beta_1}\Bigl(z - \alpha kl
+ \alpha_1 l(l-1)/2 + \beta k(k-1)/2\Bigr),
\]
we see that \(k, l, m \in \mathbb{Z}\) since \(|1+\alpha + \beta_1| = 1\).
Hence \(\langle a, b \rangle^{(\circ)} = N_{2,2}\), and \(B\) is uniquely
determined on all of \(N_{2,2}\) by Lemma~\ref{Step}.

2) Suppose for contradiction that \(c \in \langle a, b \rangle^{(\circ)}\).
Then
\[
c = a^{k} b^{l} c^{m(1+\alpha + \beta_1) + \alpha k l
- \alpha_1 l(l-1)/2 - \beta k(k-1)/2}
\]
for some \(k, l, m \in \mathbb{Z}\), which implies \(k = l = 0\) and
\(1 = m(1+\alpha + \beta_1) = m t_f\). Since \(|t_f| > 1\), no such integer
\(m\) exists, so \(c \notin \langle a, b \rangle^{(\circ)}\).

Suppose now that \(f\) extends to an RB-operator \(B\) on \(N_{2,2}\), and
write \(B(c) = a^x b^y c^z\) for some \(x, y, z \in \mathbb{Z}\). Since
\(c \in Z(N_{2,2})\), we have \(c \circ c = c B(c) c B(c)^{-1} = c^2\), and by
induction \(c^{\circ(k)} = c^k\) for all \(k \in \mathbb{Z}\). On the other
hand, by Lemma~\ref{Step}(3),
\[
[a, b]_\circ = c^{t_f} \qquad \text{and} \qquad
B\bigl([a, b]_\circ\bigr) = c^{\delta_f}.
\]
Hence \(c^{\circ(t_f)} = c^{t_f} = [a, b]_\circ\). Since
\(B \colon (N_{2,2}, \circ) \to (N_{2,2}, \cdot)\) is a group homomorphism,
applying \(B\) to the left-hand side yields
\[
B\bigl(c^{\circ(t_f)}\bigr) = B(c)^{t_f}
= (a^x b^y c^z)^{t_f}
= a^{x t_f} b^{y t_f} c^{z t_f - x y t_f(t_f-1)/2},
\]
whereas applying \(B\) to the right-hand side gives
\(B\bigl([a, b]_\circ\bigr) = c^{\delta_f}\). Equating exponents of \(a, b, c\)
in
\[
a^{x t_f} b^{y t_f} c^{z t_f - x y t_f(t_f-1)/2} = c^{\delta_f}
\]
gives \(x t_f = 0\), \(y t_f = 0\), and \(z t_f - x y t_f(t_f-1)/2= \delta_f\). Since
\(t_f \neq 0\), we get \(x = y = 0\). Thus
\(z = \delta_f / t_f \in \mathbb{Z}\), which contradicts the hypothesis that
\(t_f\) does not divide \(\delta_f\).

3) By Lemma~\ref{Step}(3), \([a, b]_\circ^{\circ(k)} = c^{k t_f}\) for every
\(k \in \mathbb{Z}\). When \(t_f = 0\), we obtain
\([a, b]_\circ = \bar{a} \circ \bar{b} \circ a \circ b = e\), so
\(a \circ b = b \circ a\) and \(\langle a, b \rangle^{(\circ)}\) is abelian.
Moreover, the  condition \(B(c)^{t_f} = c^{\delta_f}\) from
part~(2) reduces to \(e = e\) when \(t_f = \delta_f = 0\).

Let \(B(c) = a^{x_0} b^{y_0} c^{z_0}\) for \(x_0, y_0, z_0 \in \mathbb{Z}\).
Using \(b^{y_0} a^{\alpha} = a^{\alpha} b^{y_0} c^{-\alpha y_0}\), we compute
\[
B(c)B(a) = (a^{x_0} b^{y_0} c^{z_0})(a^{\alpha} b^{\beta} c^{\gamma})
= a^{x_0 + \alpha} b^{y_0 + \beta} c^{z_0 + \gamma - \alpha y_0}.
\]
On the other hand, since \(c\) is central and
\(B(c) a B(c)^{-1} = a^{x_0} b^{y_0} a b^{-y_0} a^{-x_0} = a c^{-y_0}\), we
have \(c \cdot B(c) a B(c)^{-1} = a c^{1 - y_0}
= a \circ c^{\circ(1 - y_0)}\). Therefore,
\[
B\bigl(c \cdot B(c) a B(c)^{-1}\bigr) = B(a) \cdot B(c)^{1 - y_0}.
\]
Using the equality
$$
B(c)^{1 - y_0} = a^{x_0(1-y_0)} b^{y_0(1-y_0)}
c^{z_0(1-y_0) + \frac{1}{2}x_0 y_0^2(1-y_0)}
$$
and  the equality
$$
b^{\beta} a^{x_0(1-y_0)} = a^{x_0(1-y_0)} b^{\beta}
c^{-\beta x_0(1-y_0)},
$$
we obtain
\begin{align*}
B\bigl(c \cdot B(c) a B(c)^{-1}\bigr)
&= (a^{\alpha} b^{\beta} c^{\gamma})
\Bigl(a^{x_0(1-y_0)} b^{y_0(1-y_0)}
c^{z_0(1-y_0) + \frac{1}{2}x_0 y_0^2(1-y_0)}\Bigr) \\
&= a^{\alpha + x_0(1-y_0)} b^{\beta + y_0(1-y_0)}
c^{\gamma + z_0(1-y_0) - \beta x_0(1-y_0)
+ \frac{1}{2}x_0 y_0^2(1-y_0)}.
\end{align*}
Comparing the exponents of \(a, b, c\) in
\(B(c)B(a) = B\bigl(c \cdot B(c) a B(c)^{-1}\bigr)\) yields
\[
x_0 + \alpha = \alpha + x_0(1-y_0), \qquad
y_0 + \beta = \beta + y_0(1-y_0),
\]
\[
z_0 + \gamma - \alpha y_0 = \gamma + z_0(1-y_0)
- \beta x_0(1-y_0) + \tfrac{1}{2}x_0 y_0^2(1-y_0).
\]
The second equation gives \(y_0^2 = 0\), hence \(y_0 = 0\); the first equation
is then satisfied, and the third reduces to \(x_0 \beta = 0\).

We now test the RB identity for the pair \((c,b)\), i.e.
\[
B(c)B(b)=B\bigl(cB(c)bB(c)^{-1}\bigr).
\]
With \(B(c)=a^{x_0}c^{z_0}\) (using \(y_0=0\)) and
\(B(b)=a^{\alpha_1}b^{\beta_1}c^{\gamma_1}\), and using
\(b^{0}a^{\alpha_1}=a^{\alpha_1}b^{0}\), the left-hand side is
\[
B(c)B(b)=a^{x_0+\alpha_1}\,b^{\beta_1}\,c^{z_0+\gamma_1-\alpha_1\cdot 0}
=a^{x_0+\alpha_1}b^{\beta_1}c^{z_0+\gamma_1}.
\]
For the right-hand side, since \(c\) is central,
\[
B(c)bB(c)^{-1}=a^{x_0}c^{z_0}\,b\,c^{-z_0}a^{-x_0}
=a^{x_0}b\,a^{-x_0}=b\,c^{x_0},
\]
where we used \(b\,a^{-x_0}=a^{-x_0}b\,c^{x_0}\). Hence
\[
cB(c)bB(c)^{-1}=b\,c^{1+x_0}=b\circ c^{\circ(1+x_0)}
\]
 and therefore
\[
B\bigl(cB(c)bB(c)^{-1}\bigr)=B(b)\cdot B(c)^{1+x_0}.
\]
Now
\[
B(c)^{1+x_0}=a^{x_0(1+x_0)}\,c^{z_0(1+x_0)},
\]
so
\[
B\bigl(cB(c)bB(c)^{-1}\bigr)
=a^{\alpha_1+x_0(1+x_0)}\,b^{\beta_1}\,
c^{\gamma_1+z_0(1+x_0)-\beta_1 x_0(1+x_0)}.
\]
Comparing the exponents of \(a,b,c\) in
\(B(c)B(b)=B\bigl(cB(c)bB(c)^{-1}\bigr)\) yields
\[
x_0+\alpha_1=\alpha_1+x_0(1+x_0), \qquad
\beta_1=\beta_1,
\]
\[
z_0+\gamma_1=\gamma_1+z_0(1+x_0)-\beta_1 x_0(1+x_0),
\]
hence \(x_0^2=0\), i.e.\ \(x_0=0\). Together with \(y_0=0\) obtained above,
this gives \(B(c)=c^{z_0}\) with \(z_0\in\mathbb{Z}\).
The remaining instances of the RB identity are automatic: those involving only elements of $\langle a,b\rangle^{(\circ)}$ hold by hypothesis, while those involving $c$ follow from the centrality of $c$.
\end{proof}

The next example shows that not any map $f$ on the generators $a$ and $b$ of $N_{2,2}$ can  be extended to a Rota--Baxter operator $B \colon N_{2,2} \to N_{2,2}$.

\begin{example}
If $f(a) = ab$ and $f(b) = b$, then $t_f = 3$ and $\delta_f = 1$. By Theorem~\ref{Theorem 3.11}(2), this map cannot be extended to an RB-operator on $N_{2,2}$.
\end{example}

The condition $c^{t_f} = e$ does not suffice for $f$ to extend to an RB-operator on arbitrary quotient groups.

\begin{example}
Consider the following quotient group $Q := N_{2,2} / N_{2,2}^3$ of $N_{2,2}$:
\[
Q = \langle a, b, c \mid c = [a, b],\ a^3 = b^3 = c^3 = [c, a] = [c, b] = e \rangle.
\]
This group has exponent $3$ and order $27$. Put $f(a) = a$ and $f(b) = b$.

We have
\[
a^{\circ(2)} = a^2, \qquad a^{\circ(3)} = e, \qquad b^{\circ(2)} = b^2, \qquad b^{\circ(3)} = e, \qquad [a, b]_\circ = c^3 = e.
\]
Thus $\langle a, b \rangle^{(\circ)}$ is abelian, isomorphic to $\mathbb{Z}_3 \times \mathbb{Z}_3$, and its non-trivial elements are $a$, $a^2$, $b$, $b^2$, together with
\[
a \circ b = a b c, \qquad a^{\circ(2)} \circ b = a^2 b c^2, \qquad a \circ b^{\circ(2)} = a b^2 c^2, \qquad a^{\circ(2)} \circ b^{\circ(2)} = a^2 b^2 c.
\]
On this subgroup, the RB-operator is determined by $B(a) = a$, $B(b) = b$, and
\[
B(a^{\circ(2)}) = a^2, \qquad B(b^{\circ(2)}) = b^2, \qquad B([a, b]_\circ) = e.
\]
Hence, $\langle a, b \rangle^{(\circ)} \neq Q$. In particular, $\langle a, b \rangle^{(\circ)}$ does not contain the $18$ elements
\[
c,\ c^2,\ ab,\ a^2b,\ a b^2,\ a^2 b^2,\ a^i c^j,\ b^i c^j,\ ab c^2,\ a b^2 c,\ a^2 b c,\ a^2 b^2 c^2, \qquad i, j \in \{ 1, 2 \}.
\]
To extend $f$ to an RB-operator on $Q$, we would need to define $B(c) = a^x b^y c^z$ for some $x, y, z \in \mathbb{Z}_3$. Since $a \circ b = b \circ a$, applying the homomorphism $B \colon (Q, \circ) \to (Q, \cdot)$ yields $B(a \circ b) = B(b \circ a)$, i.e., $B(a)B(b) = B(b)B(a)$. However, this means $ab = ba$ in $Q$, which is false. Thus $f$ cannot be extended to an RB-operator on $Q$.
\end{example}

\bigskip

Suppose now that $t_f = 0$ in $N_{2,2}$. Then $a \circ b = b \circ a$. If $f$ extends to a RB-operator $B$ on $N_{2,2}$, applying $B$ to both sides of $a \circ b = b \circ a$ gives $B(a)B(b) = B(b)B(a)$, that is,
\[
a^{\alpha+\alpha_1}b^{\beta+\beta_1} c^{\gamma+\gamma_1 - \alpha_1 \beta} = a^{\alpha+\alpha_1}b^{\beta+\beta_1} c^{\gamma+\gamma_1 - \alpha \beta_1}.
\]
Hence $\alpha_1 \beta = \alpha \beta_1$, i.e., $\delta_f = 0$. We thus obtain the following necessary condition.

\begin{proposition}
If $B$ is an RB-operator on $N_{2,2}$ such that $t_f = 0$, then $\delta_f = 0$, where $f(a) = B(a)$ and $f(b) = B(b)$.
\end{proposition}

This proposition alone does not guarantee extendability: it provides only the necessary condition \(\delta_f=0\), but the existence of extensions when \(t_f=\delta_f=0\) is shown by Theorem~\ref{Theorem 3.11}(3). We illustrate this in the following example.

\begin{example}\label{example 3.16}
Define the following map on the generators of \(N_{2,2}\):
\[
f \colon
\begin{cases}
a \mapsto c^{\gamma}, \\
b \mapsto b^{-1} c^{\gamma_1},
\end{cases}
\]
for some integers \(\gamma, \gamma_1 \in \mathbb{Z}\). Here
\(\alpha = \beta = \alpha_1 = 0\) and \(\beta_1 = -1\), so
\(t_f = 1 + 0 - 1 = 0\) and \(\delta_f = 0\). In particular,
\(\langle a, b \rangle^{(\circ)}\) is abelian and properly contained in
\(N_{2,2}\) (since \(c \notin \langle a, b \rangle^{(\circ)}\)).

To extend \(f\) to an RB-operator on \(N_{2,2}\), set
\[
B(c) = a^x b^y c^z, \qquad x, y, z \in \mathbb{Z}.
\]
 By Theorem~\ref{Theorem 3.11}(3), the only possible extensions of $f$ are the operators $B(c) = c^z$ with $z \in \mathbb{Z}$. The resulting skew brace is described in Theorem~\ref{Thm:YBE_N2_Exemple_Exact} below.

\end{example}

\bigskip

\subsection{Extensions of maps on generators to RB--operators of $N_{3,2}$}
We study Question~\ref{Question 3.9} for the free nilpotent group of class $2$ and rank 3:
\[
N_{3,2} = \langle a,b,c \mid [[x,y],z] = e,\ x,y,z \in \{a,b,c\} \rangle.
\]
Put $d_1 = [a,b]$, $d_2 = [a,c]$, and $d_3 = [b,c]$. Every element $u \in N_{3,2}$ can be written uniquely in the normal form
\[
u = a^{t_1}b^{t_2}c^{t_3}d_1^{t_4}d_2^{t_5}d_3^{t_6}, \qquad t_1, \ldots, t_6 \in \mathbb{Z}.
\]

Define a map $f$ on the generators $\{a,b,c\}$ of $N_{3,2}$ by
\[
f \colon
\begin{cases}
a \mapsto a^{\alpha_1} b^{\alpha_2} c^{\alpha_3}d_1^{\alpha_4}d_2^{\alpha_5}d_3^{\alpha_6}, \\
b \mapsto a^{\beta_1} b^{\beta_2} c^{\beta_3}d_1^{\beta_4}d_2^{\beta_5}d_3^{\beta_6}, \\
c \mapsto a^{\gamma_1} b^{\gamma_2} c^{\gamma_3}d_1^{\gamma_4}d_2^{\gamma_5}d_3^{\gamma_6},
\end{cases}
\]
for $\alpha_i, \beta_i, \gamma_i \in \mathbb{Z}$ ($1 \leq i \leq 6$). Let $[f]$ denote the $3 \times 3$ matrix of exponents of $f$ modulo $N_{3,2}'$:
\[
[f] = \begin{pmatrix} \alpha_1 & \alpha_2 & \alpha_3 \\ \beta_1 & \beta_2 & \beta_3 \\ \gamma_1 & \gamma_2 & \gamma_3 \end{pmatrix}.
\]
We associate to $[f]$ three matrices $M_1$, $M_2$, and $M_3$, corresponding to the projections onto the three two-generator pairs $(a,b)$, $(a,c)$, and $(b,c)$:
\[
M_1 = \begin{pmatrix} \alpha_1 & \alpha_2 & 0 \\ \beta_1 & \beta_2 & 0 \\ 0 & 0 & 0 \end{pmatrix}, \qquad
M_2 = \begin{pmatrix} \alpha_1 & 0 & \alpha_3 \\ 0 & 0 & 0 \\ \gamma_1 & 0 & \gamma_3 \end{pmatrix}, \qquad
M_3 = \begin{pmatrix} 0 & 0 & 0 \\ 0 & \beta_2 & \beta_3 \\ 0 & \gamma_2 & \gamma_3 \end{pmatrix}.
\]

In analogy with the notation for $N_{2,2}$, we put
\begin{align*}
t_{M_1} &= 1 + \alpha_1 + \beta_2, & t_{M_2} &= 1 + \alpha_1 + \gamma_3, & t_{M_3} &= 1 + \beta_2 + \gamma_3, \\
\delta_{M_1} &= \alpha_1 \beta_2 - \beta_1 \alpha_2, & \delta_{M_2} &= \alpha_1 \gamma_3 - \gamma_1 \alpha_3, & \delta_{M_3} &= \beta_2 \gamma_3 - \gamma_2 \beta_3.
\end{align*}

Similarly to the case of $N_{2,2}$, assuming $f$ extends to an RB-operator $B$ on $\langle a,b,c\rangle^{(\circ)}$, we obtain by induction the following lemma.

\begin{lemma}\label{lemma 3.17}
In $\langle a,b,c\rangle^{(\circ)}$, for any integer $k \in \mathbb{Z}$, the following identities hold:
\begin{enumerate}
\item $a^{\circ(k)} = a^k d_1^{- \alpha_2 k(k-1)/2}d_2^{- \alpha_3 k(k-1)/2}$ and
\[
B\bigl(a^{\circ(k)}\bigr) = a^{k \alpha_1} b^{k \alpha_2} c^{k \alpha_3}d_1^{k\alpha_4- \alpha_1\alpha_2 k(k-1)/2}d_2^{k\alpha_5- \alpha_1\alpha_3 k(k-1)/2}d_3^{k\alpha_6- \alpha_2\alpha_3 k(k-1)/2};
\]
\item $b^{\circ(k)} = b^k d_1^{ \beta_1 k(k-1)/2}d_3^{- \beta_3 k(k-1)/2}$ and
\[
B\bigl(b^{\circ(k)}\bigr) = a^{k \beta_1} b^{k \beta_2} c^{k \beta_3}d_1^{k\beta_4- \beta_1\beta_2 k(k-1)/2}d_2^{k\beta_5- \beta_1\beta_3 k(k-1)/2}d_3^{k\beta_6- \beta_2\beta_3 k(k-1)/2};
\]
\item $c^{\circ(k)} = c^k d_2^{ \gamma_1 k(k-1)/2}d_3^{\gamma_2 k(k-1)/2}$ and
\[
B\bigl(c^{\circ(k)}\bigr) = a^{k \gamma_1} b^{k \gamma_2} c^{k \gamma_3}d_1^{k\gamma_4- \gamma_1\gamma_2 k(k-1)/2}d_2^{k\gamma_5- \gamma_1\gamma_3 k(k-1)/2}d_3^{k\gamma_6- \gamma_2\gamma_3 k(k-1)/2};
\]
\item $[a, b]_\circ^{\circ(k)} = d_1^{k(1+\alpha_1+\beta_2)}d_2^{k\beta_3}d_3^{-k\alpha_3}$ and
\[
B\bigl([a, b]_\circ^{\circ(k)}\bigr) = d_1^{k(\alpha_1\beta_2-\beta_1\alpha_2)}d_2^{k(\alpha_1\beta_3-\beta_1\alpha_3)}d_3^{k(\alpha_2\beta_3-\beta_2\alpha_3)};
\]
\item $[a, c]_\circ^{\circ(k)} = d_2^{k(1+\alpha_1+\gamma_3)}d_1^{-k\gamma_2}d_3^{k\alpha_2}$ and
\[
B\bigl([a, c]_\circ^{\circ(k)}\bigr) = d_1^{k(\alpha_1\gamma_2-\gamma_1\alpha_2)}d_2^{k(\alpha_1\gamma_3-\gamma_1\alpha_3)}d_3^{k(\alpha_2\gamma_3-\gamma_2\alpha_3)};
\]
\item $[b, c]_\circ^{\circ(k)} = d_3^{k(1+\beta_2+\gamma_3)}d_1^{-k\gamma_1}d_2^{k\beta_1}$ and
\[
B\bigl([b, c]_\circ^{\circ(k)}\bigr) = d_1^{k(\beta_1\gamma_2-\gamma_1\beta_2)}d_2^{k(\beta_1\gamma_3-\gamma_1\beta_3)}d_3^{k(\beta_2\gamma_3-\gamma_2\beta_3)}.
\]
\end{enumerate}
\end{lemma}

Thus, any element \(W_\circ \in \langle a,b,c\rangle^{(\circ)}\) can be written
in the normal form
\begin{align*}
W_\circ &:= a^{\circ(k)} \circ b^{\circ(l)} \circ c^{\circ(m)}
\circ [a, b]_\circ^{\circ(k_1)} \circ [a, c]_\circ^{\circ(l_1)}
\circ [b, c]_\circ^{\circ(m_1)} \\
&= a^k b^l c^m\,
d_1^{\,k_1(1+\alpha_1+\beta_2) - l_1\gamma_2 - m_1\gamma_1
+ \Phi_1(k,l)} \\
&\quad \cdot d_2^{\,k_1\beta_3 + l_1(1+\alpha_1+\gamma_3) + m_1\beta_1
+ \Phi_2(k,l,m)} \\
&\quad \cdot d_3^{\,-k_1\alpha_3 + l_1\alpha_2 + m_1(1+\beta_2+\gamma_3)
+ \Phi_3(k,l,m)},
\end{align*}
for $k, l, m, k_1, l_1, m_1 \in \mathbb{Z}$, where
\begin{align*}
\Phi_1(k,l) &= -\tfrac{\alpha_2 k(k-1)}{2} + \tfrac{\beta_1 l(l-1)}{2} + \alpha_1 k l, \\
\Phi_2(k,l,m) &= -\tfrac{\alpha_3 k(k-1)}{2} + \tfrac{\gamma_1 m(m-1)}{2} + \alpha_1 k m + \beta_1 l m, \\
\Phi_3(k,l,m) &= -\tfrac{\beta_3 l(l-1)}{2} + \tfrac{\gamma_2 m(m-1)}{2} - \alpha_3 k l + \alpha_2 k m + \beta_2 l m.
\end{align*}

\begin{theorem}\label{Theorem 3.18}
Let
\[
\Delta = \det \begin{pmatrix}
t_{M_1} & -\gamma_2 & -\gamma_1 \\
\beta_3 & t_{M_2} & \beta_1 \\
-\alpha_3 & \alpha_2 & t_{M_3}
\end{pmatrix}.
\]
\begin{enumerate}
\item If $|\Delta| = 1$, then $\langle a,b,c \rangle^{(\circ)} = N_{3,2}$ and the map $f$ extends uniquely to an RB-operator on $N_{3,2}$.

\item Suppose that one of the following three conditions holds:
\begin{itemize}
\item[(i)] $\alpha_3 = \beta_3 = \gamma_1 = \gamma_2 = 0$, $|t_{M_1}| > 1$, and $t_{M_1} \nmid \delta_{M_1}$;
\item[(ii)] $\alpha_2 = \beta_1 = \beta_3 = \gamma_2 = 0$, $|t_{M_2}| > 1$, and $t_{M_2} \nmid \delta_{M_2}$;
\item[(iii)] $\alpha_2 = \alpha_3 = \beta_1 = \gamma_1 = 0$, $|t_{M_3}| > 1$, and $t_{M_3} \nmid \delta_{M_3}$.
\end{itemize}
Then $\langle a,b,c \rangle^{(\circ)} \neq N_{3,2}$ and the map $f$ cannot be extended to an RB-operator on $N_{3,2}$.
\end{enumerate}
\end{theorem}

\begin{proof}
1) The inclusion \(\langle a, b, c \rangle^{(\circ)} \subseteq N_{3,2}\) is
evident. For the reverse inclusion, let
$$
g = a^x b^y c^z d_1^{u_1} d_2^{u_2} d_3^{u_3} \in N_{3,2}
$$
 be arbitrary.
We seek integers \(k, l, m, k_1, l_1, m_1\) such that \(g = W_\circ\).

Comparing the exponents of the generators \(a, b, c\) in \(g = W_\circ\)
immediately gives
\[
k = x, \qquad l = y, \qquad m = z.
\]
Substituting these values into the exponents of \(d_1, d_2, d_3\) yields the
linear system in the variables \((k_1, l_1, m_1)\):
\[
\begin{pmatrix}
1+\alpha_1+\beta_2 & -\gamma_2 & -\gamma_1 \\
\beta_3 & 1+\alpha_1+\gamma_3 & \beta_1 \\
-\alpha_3 & \alpha_2 & 1+\beta_2+\gamma_3
\end{pmatrix}
\begin{pmatrix}
k_1 \\ l_1 \\ m_1
\end{pmatrix}
=
\begin{pmatrix}
u_1 - \Phi_1(x,y) \\
u_2 - \Phi_2(x,y,z) \\
u_3 - \Phi_3(x,y,z)
\end{pmatrix},
\]
with the matrix of the system is

\[
A = \begin{pmatrix}
t_{M_1} & -\gamma_2 & -\gamma_1 \\
\beta_3 & t_{M_2} & \beta_1 \\
-\alpha_3 & \alpha_2 & t_{M_3}
\end{pmatrix}.
\]
Under the condition \(|\Delta| = |\det(A)| = 1\), the integer matrix \(A\) is
invertible over \(\mathbb{Z}\) (i.e., \(A \in \mathrm{GL}_3(\mathbb{Z})\)). By
Cramer's rule, the system admits a unique integer solution
\((k_1, l_1, m_1) \in \mathbb{Z}^3\) for every choice of
\((x,y,z,u_1,u_2,u_3) \in \mathbb{Z}^6\). Hence
\(g \in \langle a, b, c \rangle^{(\circ)}\), so
\(\langle a, b, c \rangle^{(\circ)} = N_{3,2}\), and \(f\) extends uniquely
to an RB-operator on \(N_{3,2}\) by Lemma~\ref{lemma 3.17}.

\medskip
2) Assume that condition~(i) holds, namely $\alpha_3 = \beta_3 = \gamma_1 = \gamma_2 = 0$, $|t_{M_1}| = |1 + \alpha_1 + \beta_2| > 1$, and $t_{M_1} \nmid \delta_{M_1}$ (the cases where condition~(ii) or~(iii) holds follow identically by symmetry of the generators $\{a, b, c\}$).

At first, we  show that \(d_1 = [a,b] \notin \langle a, b, c \rangle^{(\circ)}\).
Indeed, if \(d_1 \in \langle a, b, c \rangle^{(\circ)}\), then writing
\(d_1 = W_\circ\) forces \(k = l = m = 0\). Since
\(\gamma_1 = \gamma_2 = 0\), comparing the exponents of \(d_1\) gives
\[
1 = k_1(1 + \alpha_1 + \beta_2) = k_1 t_{M_1};
\]
 as \(|t_{M_1}| > 1\), no integer \(k_1 \in \mathbb{Z}\) satisfies this
equation. Thus \(d_1 \notin \langle a, b, c \rangle^{(\circ)}\), and in
particular \(\langle a, b, c \rangle^{(\circ)} \neq N_{3,2}\).

Suppose for contradiction that \(f\) extends to an RB-operator
\(B \colon N_{3,2} \to N_{3,2}\), and write
\begin{equation}\label{eq:B_d1_gen}
B(d_1) = a^x b^y c^z d_1^{v_1} d_2^{v_2} d_3^{v_3},
\qquad x,y,z,v_1,v_2,v_3 \in \mathbb{Z}.
\end{equation}
Since \(d_1 \in Z(N_{3,2})\), we have
\(d_1 \circ d_1 = d_1 B(d_1) d_1 B(d_1)^{-1} = d_1^2\), so
\(d_1^{\circ(r)} = d_1^r\) for all \(r \in \mathbb{Z}\). Setting \(k = 1\) and
\(\alpha_3 = \beta_3 = 0\) in Lemma~\ref{lemma 3.17}(4) yields
\begin{equation}\label{eq:ind_comm_1}
[a, b]_\circ = d_1^{t_{M_1}} = d_1^{\circ(t_{M_1})}.
\end{equation}
Applying the group homomorphism
\(B \colon (N_{3,2}, \circ) \to (N_{3,2}, \cdot)\) to~\eqref{eq:ind_comm_1}
gives
\begin{equation}\label{eq:LHS_mapped}
B([a, b]_\circ) = B\bigl(d_1^{\circ(t_{M_1})}\bigr)
= \bigl(B(d_1)\bigr)^{t_{M_1}}
= \bigl(a^x b^y c^z d_1^{v_1} d_2^{v_2} d_3^{v_3}\bigr)^{t_{M_1}}.
\end{equation}
On the other hand, Lemma~\ref{lemma 3.17}(4) for \(k = 1\) gives
\begin{equation}\label{eq:RHS_mapped}
B([a, b]_\circ)
= d_1^{\alpha_1\beta_2-\beta_1\alpha_2}
d_2^{\alpha_1\beta_3-\beta_1\alpha_3}
d_3^{\alpha_2\beta_3-\beta_2\alpha_3}
= d_1^{\delta_{M_1}}.
\end{equation}
Equating~\eqref{eq:LHS_mapped} and~\eqref{eq:RHS_mapped}, we see that the
right-hand side lies in \(Z(N_{3,2})\), so the exponents of \(a, b, c\) on the
left-hand side must  be zero:
\[
x t_{M_1} = 0, \qquad y t_{M_1} = 0, \qquad z t_{M_1} = 0.
\]
Since \(|t_{M_1}| > 1\), this forces
\(x = y = z = 0\). Hence
\begin{equation}\label{eq:LHS_mapped1}
B([a, b]_\circ)=\bigl(d_1^{v_1} d_2^{v_2} d_3^{v_3})^{t_{M_1}}
= d_1^{v_1 t_{M_1}} d_2^{v_2 t_{M_1}} d_3^{v_3 t_{M_1}}.
\end{equation}
Comparing the exponents of \(d_1\) in~\eqref{eq:RHS_mapped} and ~\eqref{eq:LHS_mapped1}
 yields
\[
v_1 t_{M_1} = \delta_{M_1},
\qquad \text{i.e.,} \qquad
v_1 = \frac{\delta_{M_1}}{t_{M_1}}.
\]
By hypothesis \(t_{M_1} \nmid \delta_{M_1}\), so \(v_1 \notin \mathbb{Z}\),
a contradiction. Therefore, \(f\) cannot be extended to an RB-operator on
\(N_{3,2}\).
\end{proof}

\bigskip


\section{Skew  braces and solutions of the Yang--Baxter equation}\label{Yang--Baxter equation}

The general approach  from \cite{VMM} allows one to construct $\lambda$-homomorphic skew braces on $N_{n,2}$. Recall that for a group $G$, the group of \emph{IA-automorphisms} $\operatorname{IA}(G)$ consists of all automorphisms of $G$ that induce the identity on the abelianization $G/G'$. 
In the case of the free nilpotent group $N_{n,2}$ of class $2$, P.~Hall's theorem (see~\cite[Theorem~7.13]{ASM} for an explicit statement) shows that $\operatorname{IA}(N_{n,2})$ is abelian. Consequently, any choice of automorphisms $\phi_1, \dots, \phi_n \in \operatorname{IA}(N_{n,2})$ pairwise commutes, so the defining relations of $N_{n,2}$ (namely, $[[\phi_i, \phi_j], \phi_k] = \mathrm{id}$ for all $i, j, k$) and the extension conditions of~\cite{VMM} are automatically satisfied whenever the generators $x_1, \dots, x_n$ are mapped into $\operatorname{IA}(N_{n,2})$. We thus obtain the following result.

\begin{theorem}\label{thm:lambda-hom-skew-brace}
Let $N_{n,2}$ be the free nilpotent group of class $2$ and rank $n>1$, with free generators $x_1,\dots,x_n$. For  $\phi_1,\dots,\phi_n\in \operatorname{IA}(N_{n,2})$ put 
\[
\lambda \colon N_{n,2} \longrightarrow \operatorname{Aut}(N_{n,2}), \qquad \lambda(x_i) = \lambda_{x_i} = \phi_i, \qquad i = 1,\dots,n.
\]
Then $(N_{n,2},\cdot,\circ)$, where
\[
a \circ b = a \cdot \lambda_a(b), \qquad a,b \in N_{n,2},
\]
is a $\lambda$-homomorphic skew  brace.
\end{theorem}

\begin{proof}

By ~\cite[Theorem~7.13]{ASM}, $\operatorname{IA}(N_{n,2})$ is abelian. Therefore, the automorphisms $\phi_1,\dots,\phi_n \in \operatorname{IA}(N_{n,2})$ commute pairwise.

Since  $\phi_1,\dots,\phi_n$ lie in the abelian subgroup $\operatorname{IA}(N_{n,2}) \leq \operatorname{Aut}(N_{n,2})$, the assignment $x_i \mapsto \phi_i$ extends uniquely to a group homomorphism $\lambda \colon (N_{n,2}, \cdot) \to \operatorname{Aut}(N_{n,2})$. Moreover, the derived subgroup $N_{n,2}' = [N_{n,2}, N_{n,2}]$ lies in $\ker\lambda$.

Using the definition of $\operatorname{IA}(N_{n,2})$, each $\phi_i$ acts trivially on $N_{n,2}/N_{n,2}'$, so for all $1 \leq i,j \leq n$ we have
\[
x_j^{-1} \lambda_{x_i}(x_j) = x_j^{-1} \phi_i(x_j) \in N_{n,2}'.
\]
Since $N_{n,2}' \subseteq \ker\lambda$ , it follows that
\[
x_j^{-1} \lambda_{x_i}(x_j) \in \ker\lambda \qquad \text{for all } 1 \leq i,j \leq n.
\]

Recall from~\cite[Proposition~2.14]{VMM} that if $G = \langle X \rangle$ and $\lambda \colon (G, \cdot) \to \operatorname{Aut}(G, \cdot)$ is a group homomorphism satisfying $y^{-1}\lambda_x(y) \in \ker\lambda$ for all $x, y \in X$, then $b^{-1}\lambda_a(b) \in \ker\lambda$ holds for all $a, b \in G$. By~\cite[Theorem~2.3]{VMM}, this condition guarantees that $(G, \circ)$, with $a \circ b = a \cdot \lambda_a(b)$, is a group and $(G, \cdot, \circ)$ is a $\lambda$-homomorphic skew brace. Applying these results to $G = N_{n,2}$ and $X = \{x_1, \dots, x_n\}$ completes the proof.

\end{proof}

We now exhibit automorphisms \(\phi_i\) satisfying the hypotheses of Theorem~\ref{thm:lambda-hom-skew-brace}; this yields a concrete family of \(\lambda\)-homomorphic skew braces on \(N_{n,2}\).

\begin{example}\label{ex:explicit}
For $1 \le i \le n-1$, define $\phi_i \in \operatorname{IA}(N_{n,2})$ on the generators by
\[
\phi_i(x_i) = x_i c_{in}, \qquad \phi_i(x_j) = x_j \quad (j \neq i), \qquad \phi_n = \mathrm{id},
\]
where $c_{in} = [x_i,x_n] \in N_{n,2}'$. Consequently, by Theorem~\ref{thm:lambda-hom-skew-brace}, the map $\lambda \colon N_{n,2} \to \operatorname{Aut}(N_{n,2})$ defined by $\lambda(x_i) = \phi_i$ ($1 \leq i \leq n$) yields a $\lambda$-homomorphic skew  brace
\[
(N_{n,2},\cdot,\circ), \qquad a \circ b = a \cdot \lambda_a(b).
\]

Let us note several structural properties of this $\lambda$-homomorphic skew brace $(N_{n,2}, \cdot, \circ)$:
\begin{enumerate}
\item For any $a = x_1^{\alpha_1}\cdots x_n^{\alpha_n} u$ and $b = x_1^{\beta_1}\cdots x_n^{\beta_n} v$ with $u, v \in N_{n,2}'$, we have $\lambda_a = \phi_1^{\alpha_1}\cdots \phi_{n-1}^{\alpha_{n-1}}$, so the multiplicative operation takes the explicit form
\[
a \circ b = a \cdot b \cdot \prod_{i=1}^{n-1} c_{in}^{\alpha_i \beta_i}.
\]
\item Since the central factor $\prod_{i=1}^{n-1} c_{in}^{\alpha_i \beta_i} \in Z(N_{n,2})$ is symmetric in $(\alpha_i, \beta_i)$, we have $[a, b]_\circ = [a, b]$ for all $a, b \in N_{n,2}$ and $z_1 \circ z_2 = z_1 z_2$ for all $z_1, z_2 \in N_{n,2}'$. Moreover, $(N_{n,2}, \circ)$ is generated by $x_1, \dots, x_n$ (since $x_i^{\circ(\alpha)} = x_i^{\alpha} c_{in}^{\alpha(\alpha-1)/2}$ for $1 \leq i \leq n-1$ and $x_n^{\circ(\alpha)} = x_n^{\alpha}$), is nilpotent of class $2$, and satisfies $(N_{n,2}, \circ)/(N_{n,2}, \circ)' \cong \mathbb{Z}^n$; by the universal property of $N_{n,2}$, it follows that $(N_{n,2}, \circ) \cong N_{n,2}$.
\item Since the map $(a, b) \mapsto \prod_{i=1}^{n-1} c_{in}^{\alpha_i \beta_i}$ is central and bilinear modulo $N_{n,2}'$, one  checks that $(a \cdot b) \circ c = (a \circ c) \cdot c^{-1} \cdot (b \circ c)$ for all $a, b, c \in N_{n,2}$; hence $(N_{n,2}, \cdot, \circ)$ is a non-trivial two-sided skew brace.
\end{enumerate}
\end{example}

\medskip

This allows us to obtain non-degenerate set-theoretic
solutions of the Yang--Baxter equation.

\begin{theorem}\label{thm:S-YBE}
Let $N = N_{n,2}$ be the free nilpotent group of class $2$ and rank $n$, with free generators $x_1,\dots,x_n$ and derived subgroup $N' = \langle c_{ij} = [x_i,x_j] \mid 1 \le i < j \le n \rangle$. Let $\phi_1,\dots,\phi_n \in \operatorname{IA}(N)$ be the automorphisms defined in example~\ref{ex:explicit}, and let $\lambda \colon N \to \operatorname{Aut}(N)$ be the associated homomorphism. 
Then the map $S \colon N \times N \to N \times N$, which is defined on the elements 
\[
g_1 = x_1^{m_1}\cdots x_n^{m_n}\,c, \qquad
g_2 = x_1^{k_1}\cdots x_n^{k_n}\,d,
\qquad m_i, k_i \in \mathbb{Z}, \quad c, d \in N'.
\]
 by the rule
\[
S(g_1, g_2) =
\left(
g_2 \prod_{i=1}^{n-1} c_{in}^{\,m_i k_i},
\;\;
g_1 \,[g_1, g_2] \prod_{i=1}^{n-1} c_{in}^{\,-m_i k_i}
\right)
\]
is a non-degenerate set-theoretic solution to the Yang--Baxter equation.
\end{theorem}

\begin{proof}
Using the elements
\[
g_1 = x_1^{m_1}\cdots x_n^{m_n}c, \qquad
g_2 = x_1^{k_1}\cdots x_n^{k_n}d, \qquad
c, d \in N',
\]
construct an element
\[
P := \prod_{i=1}^{n-1} c_{in}^{\,m_i k_i} \in N'.
\]
By Theorem~\ref{MR4370524}, for any skew  brace $(N, \cdot, \circ)$, the map $S \colon N \times N \to N \times N$ defined by
\[
S(g_1, g_2) = \Bigl(\lambda_{g_1}(g_2),\ \lambda_{\lambda_{g_1}(g_2)}^{-1}\bigl((g_1 \circ g_2)^{-1} g_1 (g_1 \circ g_2)\bigr)\Bigr)
\]
is a non-degenerate set-theoretic solution to the Yang--Baxter equation.

We have inclusion $N' \subseteq \ker\lambda$ by the proof of Theorem~\ref{thm:lambda-hom-skew-brace}.
Since $\lambda \colon (N, \cdot) \to \operatorname{Aut}(N, \cdot)$ is a group homomorphism with $\lambda(x_i) = \phi_i$ and $c \in N' \subseteq \ker\lambda$, we have $\lambda_{g_1} = \phi_1^{m_1}\cdots\phi_n^{m_n}$. As $c_{in} \in N' = Z(N)$ is central, $\phi_i(c_{in}) = c_{in}$, and therefore
\[
\lambda_{g_1}(x_i) = \phi_i^{m_i}(x_i) = x_i\,c_{in}^{m_i} \quad (1 \le i \le n-1), \qquad
\lambda_{g_1}(x_n) = x_n, \qquad
\lambda_{g_1}(d) = d.
\]
Using again that $c_{in}$ is central in $N$, we obtain
\begin{equation}\label{eq:lamda}
\lambda_{g_1}(g_2)
= \lambda_{g_1}(x_1)^{k_1}\cdots\lambda_{g_1}(x_n)^{k_n}\,\lambda_{g_1}(d)
= \prod_{i=1}^{n-1} \bigl(x_i c_{in}^{m_i}\bigr)^{k_i}\,x_n^{k_n}\,d
= g_2 \prod_{i=1}^{n-1} c_{in}^{\,m_i k_i}
= g_2 P.
\end{equation}
We have
\[
g_1 \circ g_2 = g_1\,\lambda_{g_1}(g_2) = g_1\,g_2 P,
\]
and \(P \in N'\) is central; hence
\[
(g_1 \circ g_2)^{-1} = P^{-1} g_2^{-1} g_1^{-1},
\]
and therefore
\[
(g_1 \circ g_2)^{-1} g_1 (g_1 \circ g_2)
= P^{-1} g_2^{-1} g_1^{-1}\,g_1\,g_1\,g_2 P
= g_2^{-1} g_1 g_2.
\]
The group \(N\) is nilpotent of class \(2\), so \([g_1, g_2] = g_1^{-1} g_2^{-1} g_1 g_2 \in Z(N)\); thus \(g_2^{-1} g_1 g_2 = g_1\,[g_1, g_2]\).

Next, \(\lambda_{g_1}(g_2) = g_2 P\) with \(P \in N' \subseteq \ker\lambda\). Since \(\lambda\) is a homomorphism of \((N, \cdot)\) we have
\[
\lambda_{\lambda_{g_1}(g_2)} = \lambda_{g_2 P} = \lambda_{g_2} \lambda_P = \lambda_{g_2}
\]
and
\[
\lambda_{\lambda_{g_1}(g_2)}^{-1} = \lambda_{g_2}^{-1} = \lambda_{g_2^{-1}}.
\]
As \(g_2^{-1} g_1 g_2 = g_1\,[g_1, g_2] \equiv g_1 \pmod{N'}\)and  \(g_2^{-1} \equiv x_1^{-k_1}\cdots x_n^{-k_n} \pmod{N'}\), the same computation in \ref{eq:lamda} replacing  \(g_1\) and \(g_2\) by \(g_2^{-1}\)  and \(g_2^{-1}g_1g_2\), respectively yields 
\[
\lambda_{g_2^{-1}}\bigl(g_2^{-1} g_1 g_2\bigr)
= \bigl(g_2^{-1} g_1 g_2\bigr) \prod_{i=1}^{n-1} c_{in}^{\,-k_i m_i}
= g_1\,[g_1, g_2] \prod_{i=1}^{n-1} c_{in}^{\,-m_i k_i}.
\]
i.e., \[
\lambda_{\lambda_{g_1}(g_2)}^{-1}\bigl((g_1 \circ g_2)^{-1} g_1 (g_1 \circ g_2)\bigr)=g_1\,[g_1, g_2]\prod_{i=1}^{n-1} c_{in}^{\,-m_i k_i}
\]
Combining the two components gives
\[
S(g_1, g_2)
= \left(
g_2 \prod_{i=1}^{n-1} c_{in}^{\,m_i k_i},
\;\;
g_1\,[g_1, g_2] \prod_{i=1}^{n-1} c_{in}^{\,-m_i k_i}
\right),
\]
which completes the proof.
\end{proof}

\begin{remark}
Since $S(g_1, g_2) \equiv (g_2, g_1) \pmod{N'}$, applying $S$ simply swaps the exponent vectors $(m_1, \dots, m_n)$ and $(k_1, \dots, k_n)$ modulo $N'$. As the central elements $P = \prod_{i=1}^{n-1} c_{in}^{m_i k_i}$ and $[g_1, g_2]$ depend only on these exponents, it is immediate to iterate $S$: in particular,
\[
S^2(g_1, g_2) = \bigl(g_1\,[g_1, g_2],\; g_2\,[g_1, g_2]^{-1}\bigr) \neq (g_1, g_2),
\]
which shows that $S$ is non-involutive, and its inverse solution is given explicitly by
\[
S^{-1}(g_1, g_2) =
\left(
g_2\,[g_1, g_2] \prod_{i=1}^{n-1} c_{in}^{\,m_i k_i},
\;\;
g_1 \prod_{i=1}^{n-1} c_{in}^{\,-m_i k_i}
\right).
\]
\end{remark}

Given the family of Rota--Baxter operators on the free nilpotent group $N_{2,2}$ of class $2$ constructed in Example~\ref{example 3.16}, we now describe the induced skew  braces $(N_{2,2}, \cdot, \circ)$ and the associated set-theoretic solutions to the Yang--Baxter equation.
\begin{theorem}\label{Thm:YBE_N2_Exemple_Exact}
Let $N_{2,2} = \langle a, b \mid [c,a]=[c,b]=e \rangle$ be the free nilpotent group of class $2$ and rank $2$, where $c = [a,b]$, and let $B \colon N_{2,2} \to N_{2,2}$ be the Rota--Baxter operator defined on the generators by
\[
B(a) = c^{\gamma}, \qquad B(b) = b^{-1} c^{\gamma_1}, \qquad B(c) = c^z,
\]
for $\gamma, \gamma_1, z \in \mathbb{Z}$. Then

\begin{enumerate}
    \item  $(N_{2,2}, \cdot, \circ)$ is a non-trivial skew brace.
    \item This skew brace yields a non-involutive, non-degenerate set-theoretic solution to the Yang--Baxter equation via the map $S \colon N_{2,2} \times N_{2,2} \to N_{2,2} \times N_{2,2}$,
    \begin{equation}\label{eq:YBE_BardakovGubarev_Form_ex}
    S(g_1, g_2) = \Bigl( \lambda_{g_1}(g_2), \, B(\lambda_{g_1}(g_2))^{-1} \cdot \lambda_{g_1}(g_2)^{-1} \cdot g_1 \cdot \lambda_{g_1}(g_2) \cdot B(\lambda_{g_1}(g_2)) \Bigr),
    \end{equation}
    whose explicit coordinate form on $\mathbb{Z}^3 \times \mathbb{Z}^3$ is
    \begin{equation}\label{eq:YBE_N2_Explicite_ex}
    S\bigl((x_1, y_1, z_1), (x_2, y_2, z_2)\bigr) = \bigl( (x_2, y_2, z_2 + x_2 y_1), \, (x_1, y_1, z_1 - x_2 y_1) \bigr).
    \end{equation}
\end{enumerate}
\end{theorem}

\begin{proof}
(1) Every element $g \in N_{2,2}$ has a unique normal form $g = a^x b^y c^z$ with $x, y, z \in \mathbb{Z}$, and the generators satisfy $b^y a^x = a^x b^y c^{-yx}$. For $g_1 = a^{x_1} b^{y_1} c^{z_1}$ and $g_2 = a^{x_2} b^{y_2} c^{z_2}$, the additive product is
\begin{equation}\label{eq:step1_mult}
g_1 \cdot g_2 = a^{x_1 + x_2} b^{y_1 + y_2} c^{z_1 + z_2 - y_1 x_2}.
\end{equation}

Since $a^{\circ(x)} = a^x$, $b^{\circ(y)} = b^y$, $c^{\circ(z)} = c^z$, and $a, b, c$ pairwise commute under $\circ$ (by Example~\ref{example 3.16}), we have $g_1 = a^{\circ(x_1)} \circ b^{\circ(y_1)} \circ c^{\circ(z_1)}$. As $B \colon (N_{2,2}, \circ) \to (N_{2,2}, \cdot)$ is a group homomorphism, it follows that
\[
B(g_1) = B(a)^{x_1} \cdot B(b)^{y_1} \cdot B(c)^{z_1} = (c^{\gamma})^{x_1} \cdot (b^{-1} c^{\gamma_1})^{y_1} \cdot (c^z)^{z_1}.
\]
Since $c$ is central, collecting the powers of $c$ on the right gives
\begin{equation}\label{eq:step1_op_exact}
B(g_1) = b^{-y_1} c^{\Gamma_1}, \qquad \Gamma_1 = \gamma x_1 + \gamma_1 y_1 + z z_1 \in \mathbb{Z}.
\end{equation}
We next compute the conjugation $B(g_1) g_2 B(g_1)^{-1}$:
\[
B(g_1) g_2 B(g_1)^{-1} = \left( b^{-y_1} c^{\Gamma_1} \right) \cdot \left( a^{x_2} b^{y_2} c^{z_2} \right) \cdot \left( c^{-\Gamma_1} b^{y_1} \right) = b^{-y_1} a^{x_2} b^{y_2 + y_1} c^{z_2}.
\]
Using $b^{-y_1} a^{x_2} = a^{x_2} b^{-y_1} c^{y_1 x_2}$, we obtain
\begin{equation}\label{eq:step1_conj}
B(g_1) g_2 B(g_1)^{-1} = a^{x_2} b^{y_2} c^{z_2 + y_1 x_2}.
\end{equation}
Multiplying by $g_1$ on the left  in~\eqref{eq:step1_conj} and using $b^{y_1} a^{x_2} = a^{x_2} b^{y_1} c^{-y_1 x_2}$ yields
\begin{align*}
g_1 \circ g_2 &= (a^{x_1} b^{y_1} c^{z_1}) \cdot \left( a^{x_2} b^{y_2} c^{z_2 + y_1 x_2} \right) \\
&= a^{x_1 + x_2} b^{y_1 + y_2} c^{z_1 + z_2 - y_1 x_2 + y_1 x_2} \\
&= a^{x_1 + x_2} b^{y_1 + y_2} c^{z_1 + z_2},
\end{align*}
 Hence $(N_{2,2}, \circ) \cong \mathbb{Z}^3$ is abelian, whereas $(N_{2,2}, \cdot)$ is non-abelian, so $(N_{2,2}, \cdot, \circ)$ is a non-trivial skew brace.

(2) By Theorem~\ref{MR4370524}, the map $S$ defined in~\eqref{eq:YBE_BardakovGubarev_Form_ex} is a non-degenerate set-theoretic solution to the Yang--Baxter equation, and $S$ is involutive if and only if $(N_{2,2}, \cdot)$ is abelian. Since $(N_{2,2}, \cdot)$ is non-abelian, $S$ is non-involutive.

Let us verify the coordinate formula~\eqref{eq:YBE_N2_Explicite_ex} and check directly that $S^2 \neq \mathrm{id}$. By~\eqref{eq:step1_conj}, the first component of $S(g_1, g_2)$ is
\[
g_3 := \lambda_{g_1}(g_2) = B(g_1) g_2 B(g_1)^{-1} = a^{x_2} b^{y_2} c^{z_2 + x_2 y_1},
\]
so $x_3 = x_2$, $y_3 = y_2$, and $z_3 = z_2 + x_2 y_1$.

In the  nilpotent group $(N_{2,2}, \cdot)$ of class $2$, we have $g_3^{-1} g_1 g_3 = g_1 [g_1, g_3]$ with $[g_1, g_3] = c^{x_1 y_3 - y_1 x_3} = c^{x_1 y_2 - x_2 y_1}$. Hence
\[
K := g_3^{-1} g_1 g_3 = a^{x_1} b^{y_1} c^{z_1 + x_1 y_2 - x_2 y_1}.
\]
By~\eqref{eq:step1_op_exact}, $B(g_3) = b^{-y_2} c^{\Gamma_3}$ with $\Gamma_3 = \gamma x_2 + \gamma_1 y_2 + z z_3$, and $B(g_3)^{-1} = c^{-\Gamma_3} b^{y_2}$. Conjugating $K$ by $B(g_3)$ and using $b^{y_2} a^{x_1} = a^{x_1} b^{y_2} c^{-x_1 y_2}$, we find
\begin{align*}
Y := B(g_3)^{-1} K B(g_3) &= \left( c^{-\Gamma_3} b^{y_2} \right) \cdot \left( a^{x_1} b^{y_1} c^{z_1 + x_1 y_2 - x_2 y_1} \right) \cdot \left( b^{-y_2} c^{\Gamma_3} \right) \\
&= b^{y_2} a^{x_1} b^{y_1 - y_2} c^{z_1 + x_1 y_2 - x_2 y_1} \\
&= a^{x_1} b^{y_1} c^{z_1 + x_1 y_2 - x_2 y_1 - x_1 y_2} \\
&= a^{x_1} b^{y_1} c^{z_1 - x_2 y_1}.
\end{align*}
Combining the two components gives~\eqref{eq:YBE_N2_Explicite_ex}. Finally, applying $S$ twice yields
\begin{align*}
S^2\bigl((x_1, y_1, z_1), (x_2, y_2, z_2)\bigr)
&= S\bigl((x_2, y_2, z_2 + x_2 y_1),\, (x_1, y_1, z_1 - x_2 y_1)\bigr) \\
&= \bigl((x_1, y_1, z_1 + x_1 y_2 - x_2 y_1),\, (x_2, y_2, z_2 + x_2 y_1 - x_1 y_2)\bigr),
\end{align*}
which differs from $\bigl((x_1, y_1, z_1), (x_2, y_2, z_2)\bigr)$ whenever $x_1 y_2 \neq x_2 y_1$ (for example, for $g_1 = a$ and $g_2 = b$, we have $S^2(a,b) = (a c, b c^{-1}) \neq (a,b)$). Thus $S$ is indeed non-involutive.
\end{proof}

\bigskip


\section{Isomorphism of Rota--Baxter skew braces}\label{Iso}

Let $B$ and $B'$ be two Rota--Baxter operators on a group $G$. In~\cite{MR4370524}, the authors asked under what conditions the induced RB-skew braces $G(B)$ and $G(B')$ are isomorphic.

Recall that two Rota--Baxter groups $(G, B)$ and $(G', B')$ are called \emph{isomorphic} if there exists a group isomorphism $f \colon G \to G'$ such that $B'f = fB$.
 An isomorphism of Rota--Baxter groups is a morphism whose underlying map $f \colon G \to G'$ is a group isomorphism. 

\begin{proposition}\label{Proposition 4.1}
If $(G, B)$ and $(G, B')$ are isomorphic Rota--Baxter groups, then the skew braces $G(B)$ and $G(B')$ are isomorphic. Conversely, if $Z(G) = \{e\}$ and the skew  braces $G(B)$ and $G(B')$ are isomorphic, then $(G, B)$ and $(G, B')$ are isomorphic as Rota--Baxter groups.
\end{proposition}

\begin{proof}
Let $f \colon (G, B) \to (G, B')$ be an isomorphism of Rota--Baxter groups. Then $f$ is an automorphism of $(G, \cdot)$ satisfying $B'f = fB$. With $g \circ_{B} h := g B(g) h B(g)^{-1}$ and $g \circ_{B'} h := g B'(g) h B'(g)^{-1}$, we have
\begin{align*}
f(g \circ_{B} h) &= f\bigl(g B(g) h B(g)^{-1}\bigr) \\
&= f(g) f(B(g)) f(h) \bigl(f(B(g))\bigr)^{-1} \\
&= f(g) B'(f(g)) f(h) \bigl(B'(f(g))\bigr)^{-1} \\
&= f(g) \circ_{B'} f(h)
\end{align*}
for all $g, h \in G$. Hence $f \colon G(B) \to G(B')$ is an isomorphism of skew  braces.

Conversely, suppose that $Z(G) = \{e\}$ and let $f \colon G(B) \to G(B')$ be an isomorphism of skew  braces. Then $f$ is an automorphism of $(G, \cdot)$ such that $f(g \circ_B h) = f(g) \circ_{B'} f(h)$ for all $g, h \in G$. By the definitions of $\circ_B$ and $\circ_{B'}$, this reads
\[
f(g) f(B(g)) f(h) \bigl(f(B(g))\bigr)^{-1} = f(g) B'(f(g)) f(h) \bigl(B'(f(g))\bigr)^{-1},
\]
and cancelling $f(g)$ on the left gives
\[
f(B(g)) f(h) \bigl(f(B(g))\bigr)^{-1} = B'(f(g)) f(h) \bigl(B'(f(g))\bigr)^{-1}.
\]
Equivalently, $\bigl[\bigl(f(B(g))\bigr)^{-1} B'(f(g)),\, f(h)\bigr] = e$ for all $g, h \in G$. Since $f$ is surjective, $f(h)$ ranges over all of $G$, so $\bigl(f(B(g))\bigr)^{-1} B'(f(g)) \in Z(G) = \{e\}$ for every $g \in G$. Thus $f(B(g)) = B'(f(g))$ for all $g \in G$, i.e., $fB = B'f$, which shows that $f \colon (G, B) \to (G, B')$ is an isomorphism of Rota--Baxter groups.
\end{proof}

\begin{remark}
When $Z(G) \neq \{e\}$, the converse of Proposition~\ref{Proposition 4.1} is false in general. For example, let $G$ be any non-trivial abelian group (so $Z(G) = G \neq \{e\}$), and consider the two RB-operators $B_0(g) = e$ and $B_{-1}(g) = g^{-1}$ from Example~\ref{RBexamples}. Since $G$ is abelian, both induced skew  braces $G(B_0)$ and $G(B_{-1})$ coincide with the trivial skew brace $(G, \cdot, \cdot)$, so $G(B_0) \cong G(B_{-1})$. However, $(G, B_0)$ and $(G, B_{-1})$ are not isomorphic as Rota--Baxter groups: any morphism $f \colon (G, B_0) \to (G, B_{-1})$ must satisfy $B_{-1}(f(g)) = f(B_0(g))$, i.e., $f(g)^{-1} = f(e) = e$ for all $g \in G$, which is impossible for a bijection since $G \neq \{e\}$. (More generally, on any group $G$ with non-trivial centre, if $B \colon G \to Z(G)$ is a non-trivial group homomorphism, then $G(B) = G(B_0)$ as skew  braces, whereas $(G, B) \not\cong (G, B_0)$ as Rota--Baxter groups.)
\end{remark}
Proposition~\ref{Proposition 4.1} provides a criterion to determine whether the skew  braces $G(B)$ and $G(B')$ associated with two RB-operators $B$ and $B'$ on a group $G$ are isomorphic.

\bigskip


\section{Open questions}\label{questions}

We conclude by formulating some questions for future research.
\begin{question}\label{q:lifting_Lnc}

Let  $L_{n,c}$ be a free Lie algebra of rank $n \ge 2$ and step nilpotence $c \ge 2$. Is any graded Rota--Baxter operator $B_{\mathrm{Lie}}$ of weight $1$ on $L_{n,c}$ (i.e., satisfying $B_{\mathrm{Lie}}(L_k) \subseteq L_k$ for all $k \ge 1$) induced by a Rota--Baxter operator $B$ on $N_{n,c}$ satisfying $B(G_k) \subseteq G_k$ for all $k \ge 1$?
\end{question}

\begin{question}\label{q:extensions_N32}
Let $f$ be a map on the generators of $N_{3,2}$ as in
Theorem~\ref{Theorem 3.18}. Is there a complete classification of the
extensions of $f$ to a Rota--Baxter operator on $N_{3,2}$ when $|\Delta| > 1$?
\end{question}

\begin{question}
 Classify all Rota--Baxter operators on $N_{n,2}$. In particular, on $N_{2,2}$ and on $N_{3,2}$.
\end{question}

\bigskip


\section*{Acknowledgments}
The authors are grateful to the participants of the seminar ``\'{E}variste Galois'' at Novosibirsk State University for fruitful discussions.

Valery G. Bardakov is supported by the state contract of the Sobolev Institute of
Mathematics, SB RAS (project FWNF-2026-0029).

\end{document}